\documentclass[11pt]{amsart}
\usepackage{amsmath,amssymb,amsthm}
\usepackage{mathtools}
\usepackage{tikz-cd}
\usepackage{enumitem}
\usepackage{booktabs}
\usepackage[margin=30mm]{geometry}
\usepackage[hidelinks]{hyperref}

\newtheorem{maintheorem}{Theorem}

\newtheorem{maincorollary}[maintheorem]{Corollary}
\newcommand{\restatename}{}
\newtheorem*{restatedthm}{\restatename}
\newenvironment{restatement}[1]{\renewcommand{\restatename}{#1}\begin{restatedthm}}{\end{restatedthm}}
\numberwithin{equation}{section}
\newtheorem{theorem}{Theorem}[section]
\newtheorem{proposition}[theorem]{Proposition}
\newtheorem{lemma}[theorem]{Lemma}
\newtheorem{corollary}[theorem]{Corollary}
\theoremstyle{definition}
\newtheorem{definition}[theorem]{Definition}

\newtheorem*{restateddefn}{\restatename}
\newenvironment{restatementdef}[1]{\renewcommand{\restatename}{#1}\begin{restateddefn}}{\end{restateddefn}}
\theoremstyle{remark}
\newtheorem{remark}[theorem]{Remark}
\newtheorem*{remarkstar}{Remark}

\newcommand{\n}{\mathfrak{n}}

\newcommand{\R}{\mathbb{R}}
\newcommand{\Z}{\mathbb{Z}}
\newcommand{\Q}{\mathbb{Q}}
\newcommand{\Aut}{\operatorname{Aut}}
\newcommand{\Aff}{\operatorname{Aff}}
\newcommand{\Lie}{\operatorname{Lie}}
\newcommand{\Ad}{\operatorname{Ad}}
\newcommand{\ad}{\operatorname{ad}}
\newcommand{\id}{\mathrm{id}}
\newcommand{\eps}{\varepsilon}
\newcommand{\supp}{\operatorname{supp}}
\newcommand{\piv}{\operatorname{piv}}

\begin{document}

\title{Structure data of $S^1$-fibred nilBott manifolds}

\author{Mayumi Nakayama}
\address{National Institute of Technology, Nagaoka College,
Nishikatakai-machi, Nagaoka, \mbox{Niigata} 940-8532, Japan.}
\email{m\char95 nakayama@nagaoka-ct.ac.jp}


\begin{abstract}
$S^1$-fibred nilBott manifolds are known to be diffeomorphic to infra-nilmanifolds,
and hence to be classified by their fundamental groups.
In this paper we determine the holonomy group of an $S^1$-fibred nilBott manifold.
We show that the holonomy group is an elementary abelian $2$-group $(\Z/2)^s$ with $0\le s\le n-1$,
where $n=\dim M$,
and that it acts diagonally, by $\pm1$, on a basis of the Lie algebra adapted to the tower of fibrations.
We also give the conditions that the structure constants satisfy with respect to this basis.
Together, the holonomy signs and the structure constants form the structure data of the manifold.
Conversely, we show that a pair of structure constants and signs satisfying these conditions
is realized by an $S^1$-fibred nilBott manifold
if and only if the structure constants become rational after a suitable change of basis.
Finally, we explain how these results can be used to compute the Betti numbers.
\end{abstract}

\maketitle

\section{Introduction}\label{sec:intro}

We first recall the definition of $S^1$-fibred nilBott towers from \cite{Nak}.
Consider a sequence of aspherical manifolds
\begin{equation}\label{eq:tower}
  M_n\longrightarrow M_{n-1}\longrightarrow\cdots\longrightarrow M_2\longrightarrow M_1=S^1\longrightarrow\{\mathrm{pt}\},
\end{equation}
and write $\pi_i=\pi_1(M_i)$ and $X_i$ for the universal covering of $M_i$.

\begin{definition}[{\cite[Definition~1.1]{Nak}}]\label{def:tower}
The sequence \eqref{eq:tower} is an \emph{$S^1$-fibred nilBott tower}
if the following hold for $i=2,\dots,n$:
\begin{enumerate}[label=\textup{\Roman*.}]
\item $M_i$ is a fibre space over $M_{i-1}$ with fibre $S^1=\R/\Z$.
\item For the group extension
  \begin{equation}\label{eq:extension}
    1\longrightarrow\Z\longrightarrow\pi_i\longrightarrow\pi_{i-1}\longrightarrow1
  \end{equation}
  associated with the fibre space in~I,
  there is a $\pi_i$-equivariant principal bundle $\R\to X_i\to X_{i-1}$.
\item Each $\pi_i$ normalizes $\R$.
\end{enumerate}
The top space $M=M_n$ is called an $n$-dimensional \emph{$S^1$-fibred nilBott manifold}.
\end{definition}

\begin{remarkstar}
The fibre space in~I is a smooth fibre bundle, and conditions II and III follow from~I.
Indeed, starting from $M_1=S^1$, each $M_i$ is aspherical by induction,
so the homotopy exact sequence gives the extension \eqref{eq:extension}, and $\Z\to\pi_i$ is injective.
Pulling back $M_i\to M_{i-1}$ along the universal covering $X_{i-1}\to M_{i-1}$,
we obtain a circle bundle $E\cong X_{i-1}\times S^1$ over the contractible space $X_{i-1}$.
Since $E$ is a covering space of $M_i$, the universal covering $X_{i-1}\times\R$ of $E$ is the universal covering $X_i$ of $M_i$.
Thus we obtain a fibre bundle $X_i\to X_{i-1}$ with fibre $\R$.
Take a Riemannian metric on $M_i$ for which every fibre has length $1$, and lift it to $X_i$.
Since $X_i$ is simply connected, the fibres of $X_i\to X_{i-1}$ can be oriented consistently,
and $\R$ acts on $X_i$ by translating each fibre by arc length;
this makes $X_i\to X_{i-1}$ a principal $\R$-bundle.
The group $\pi_i$ acts by isometries mapping fibres to fibres, so it normalizes $\R$,
and the projection is equivariant with respect to $\pi_i\to\pi_{i-1}$.
Since the fibres of $M_i\to M_{i-1}$ have length $1$, the subgroup $\Z$ in \eqref{eq:extension} acts as $\Z\subset\R$.
\end{remarkstar}

Real Bott manifolds \cite{KM, CMO}, which are the total spaces of iterated $\R P^1$-bundles
whose structure groups are diagonal, are typical examples;
they are closed flat Riemannian manifolds.

In \cite{Nak} it was shown that every $S^1$-fibred nilBott manifold is diffeomorphic to an infra-nilmanifold.
More precisely, the class of each group extension \eqref{eq:extension} lies in the twisted cohomology group $H^2_\varphi(\pi_{i-1};\Z)$.
If all these classes are of finite order, $M$ is diffeomorphic to a closed flat Riemannian manifold
(\emph{finite type});
otherwise $M$ is diffeomorphic to an infra-nilmanifold which is not diffeomorphic to any flat manifold
(\emph{infinite type}) \cite[Theorem~1.2]{Nak}.
Independently, Lee and Masuda \cite{LM} showed that the total space of an arbitrary iterated circle bundle
is homeomorphic to an infra-nilmanifold, and that some $2^{n-1}$-fold covering of it is homeomorphic to a nilmanifold
\cite[Theorem~1.1]{LM}; they also classified the total spaces of height $3$ up to homeomorphism.
Belegradek later showed that every iterated circle bundle is almost flat, and hence, by the work of Gromov and Ruh,
diffeomorphic to an infra-nilmanifold \cite[Theorem~2]{Bel}.
Since infra-nilmanifolds are determined up to (affine) diffeomorphism by their fundamental groups
\cite{Aus, LR-book, Dek},
$S^1$-fibred nilBott manifolds are classified by their fundamental groups.

By the remark following Definition~\ref{def:tower}, $S^1$-fibred nilBott manifolds are the same as
the total spaces of iterated circle bundles; hence the results of \cite{LM} and \cite{Bel} are results on
$S^1$-fibred nilBott manifolds, and conversely the results of this paper apply to the total spaces of all iterated circle bundles.
In this paper we use the infra-nilmanifold structure constructed in \cite{Nak},
which carries a Seifert structure compatible with the tower of fibrations.

Let $\Gamma\backslash N$ be the infra-nilmanifold diffeomorphic to $M$, where $N$ is a simply connected nilpotent Lie group
and $\Gamma\subset N\rtimes\Aut(N)$ is the almost-Bieberbach group obtained in \cite{Nak}.
Let $\n$ be the Lie algebra of $N$, let $\Delta=\Gamma\cap N$ be the subgroup of pure translations,
and let
\[
  H=\{\,d\alpha\in\Aut(\n) : \alpha\in F\,\}\cong F=\Gamma/\Delta
\]
be the holonomy group, where $d\alpha$ is the differential of the linear part of an element of $\Gamma$ over $\alpha\in F$
(see \S\ref{subsec:holflag}).

The tower of fibrations \eqref{eq:tower} gives a flag of ideals
$\n=\n_1\supset\n_2\supset\cdots\supset\n_n\supset\n_{n+1}=0$ with $\dim\n_k=n-k+1$,
where $\n_k$ is the Lie algebra of the kernel of $N\to N_{k-1}$
(see Definition~\ref{def:flag}).
A basis $x_1,\dots,x_n$ of $\n$ with $\n_k=\langle x_k,\dots,x_n\rangle$ for all $k$ is called a basis \emph{adapted to the flag}.
The purpose of this paper is to prove the following Theorem~\ref{thm:A}.

\begin{maintheorem}\label{thm:A}
Let $M$ be an $n$-dimensional $S^1$-fibred nilBott manifold.
\begin{enumerate}[label=\textup{(\arabic*)}]
\item There is a basis $x_1,\dots,x_n$ of $\n$ adapted to the flag
  such that every $h\in H$ acts diagonally:
  $h\,x_k=\eps_k(h)\,x_k$ with $\eps_k(h)\in\{\pm1\}$.
  Moreover $\eps_1\equiv1$.
\item $H\cong\Gamma/\Delta\cong(\Z/2)^s$ for some $0\le s\le n-1$.
\item Write $[x_i,x_j]=\sum_k c_{ij}^k\,x_k$.
  If $c_{ij}^k\neq0$, then $k>\max(i,j)$ and $\eps_i\eps_j=\eps_k$ as characters of $H$.
\end{enumerate}
\end{maintheorem}

For finite type, the holonomy group was shown to be isomorphic to $(\Z/2)^s$ in \cite[Proposition~3.3]{Nak};
Theorem~\ref{thm:A} proves it anew for every $M$.

We call a basis as in (1) a \emph{diagonal adapted basis} of $M$.
Put $c=(c_{ij}^k)$ and $\eps=(\eps_1,\dots,\eps_n)$.
We call $(c,\eps)$ the \emph{structure data} of $M$
with respect to a diagonal adapted basis.

The condition $\eps_1\equiv1$ says that the holonomy never reverses the base circle.
The bound $s\le n-1$ improves the bound $s\le n$ of \cite[Proposition~3.3]{Nak} even for finite type.
It is also consistent with the result of Lee and Masuda quoted above:
the nilmanifold $\Delta\backslash N$ is a regular covering of $M$ of degree $|H|=2^s\le2^{n-1}$.

Furthermore, as the converse problem to Theorem~\ref{thm:A}, we give a necessary and sufficient condition for a group $H$ and a pair $(c,\eps)$
satisfying conditions (i)--(iii) of the following definition to be the structure data of an $S^1$-fibred nilBott manifold.

\begin{definition}\label{def:admissible}
Let $H\subset\{1\}\times\{\pm1\}^{n-1}$ be a subgroup,
let $\eps_k(h)$ denote the $k$-th coordinate of $h\in H$, and put $\eps=(\eps_1,\dots,\eps_n)$.
Let $c=(c_{ij}^k)_{1\le i,j,k\le n}$ be real numbers with $c_{ji}^k=-c_{ij}^k$.
The pair $(c,\eps)$ is called an \emph{admissible pair for $H$} if the following hold:
\begin{enumerate}[label=\textup{(\roman*)}]
\item $c$ satisfies the Jacobi identity;
\item $c_{ij}^k\neq0$ implies $k>\max(i,j)$;
\item $c_{ij}^k\neq0$ implies $\eps_i(h)\eps_j(h)=\eps_k(h)$ for all $h\in H$.
\end{enumerate}
\end{definition}

By Theorem~\ref{thm:A}, the structure data of every $S^1$-fibred nilBott manifold is an admissible pair for its holonomy group $H$.
Here we regard $H\subset\Aut(\n)$ as a subgroup of $\{1\}\times\{\pm1\}^{n-1}$ via $h\mapsto(\eps_1(h),\dots,\eps_n(h))$,
which is injective because $H$ acts diagonally.
Our second main result is a converse for rational structure constants.

\begin{maintheorem}\label{thm:B}
Let $H\subset\{1\}\times\{\pm1\}^{n-1}$ be a subgroup, and let $(c,\eps)$ be an admissible pair for $H$
with $c_{ij}^k\in\Q$ for all $i,j,k$.
Then there exists an $S^1$-fibred nilBott manifold whose structure data with respect to some diagonal adapted basis is $(c,\eps)$.
\end{maintheorem}

\begin{maincorollary}\label{cor:C}
Let $H\subset\{1\}\times\{\pm1\}^{n-1}$ be a subgroup, and let $(c,\eps)$ be an admissible pair for $H$.
Then the following are equivalent.
\begin{enumerate}[label=\textup{(\roman*)}]
\item $(c,\eps)$ is the structure data of some $S^1$-fibred nilBott manifold
  with respect to a diagonal adapted basis.
\item The Lie algebra $\n$ defined by $c$ has a basis $x'$ of the form $x_k'=\sum_{j\ge k}a_{kj}x_j$,
  with $a_{kk}\neq0$ and $a_{kj}=0$ whenever $\eps_j\neq\eps_k$,
  with respect to which all structure constants of $\n$ are rational.
\end{enumerate}
\end{maincorollary}

The implication (i)$\Rightarrow$(ii) is proved in \S\ref{subsec:converse}.
It rests on Mal'cev's rational structure on $\Delta$.
Conjugation by elements of $\Gamma$ preserves this rational structure;
the point is that, after replacing it by a suitable conjugate, the holonomy itself preserves it.
The implication (ii)$\Rightarrow$(i) follows from Theorem~\ref{thm:B}.

Finally, as an application of Theorem~\ref{thm:A}, we obtain the following corollary.

\begin{maincorollary}\label{cor:D}
Let $M$ be an $S^1$-fibred nilBott manifold, let $x_1,\dots,x_n$ be a diagonal adapted basis,
and let $\theta^1,\dots,\theta^n$ be its dual basis.
Let $\eps_k$ and $c_{ij}^k$ be defined by $h\,x_k=\eps_k(h)\,x_k$ and $[x_i,x_j]=\sum_kc_{ij}^k\,x_k$, as in Theorem~\ref{thm:A}.
Then
\[
  H^*(M;\R)\cong H^*\bigl((\Lambda\n^*)^H,\,d\bigr),
\]
where $(\Lambda\n^*)^H$ is spanned by the monomials $\theta^{i_1}\wedge\cdots\wedge\theta^{i_p}$
with $\eps_{i_1}\cdots\eps_{i_p}\equiv1$,
and $d\theta^k=-\sum_{i<j}c_{ij}^k\,\theta^i\wedge\theta^j$.
\end{maincorollary}

Here the isomorphism $H^*(M;\R)\cong H^*\bigl((\Lambda\n^*)^H,d\bigr)$ follows immediately
from the classical theorem of Nomizu \cite{Nom} and a transfer argument,
but Theorem~\ref{thm:A} makes this subcomplex explicit.

Combining Theorem~\ref{thm:B} with Corollary~\ref{cor:D},
we may say that every Betti sequence computed from an admissible pair with rational $c$
is the Betti sequence of an $S^1$-fibred nilBott manifold.

For finite type with $\n$ abelian, Corollary~\ref{cor:D} reduces to the well-known description
$H^*(M;\R)\cong H^*(T^n;\R)^{H}$ for real Bott manifolds (cf.~\cite[proof of Proposition~8.2]{CMO}).
We emphasize that the cohomology formula itself is not new;
the new input is the description of the holonomy in Theorem~\ref{thm:A},
which holds for infinite type as well.

Using Corollary~\ref{cor:D}, we list the Betti numbers
for all admissible pairs $(c,\eps)$ with $n\le3$,
and for $n=4$ we give an example of infinite type, with nontrivial holonomy, whose Betti numbers
do not occur for $S^1$-fibred nilBott manifolds of finite type.

\section{Preliminaries}\label{sec:prelim}

\subsection{Infra-nilmanifolds}\label{subsec:infranil}

Let $N$ be a connected and simply connected nilpotent Lie group with Lie algebra $\n$.
The exponential map $\exp\colon\n\to N$ is a diffeomorphism,
and $A\mapsto dA$ (the differential at the identity $e$) gives an isomorphism $\Aut(N)\cong\Aut(\n)$,
with $A(\exp X)=\exp(dA\,X)$.

The affine group $\Aff(N)=N\rtimes\Aut(N)$ acts on $N$ by
$(t,A)\cdot p=t\,A(p)$, and
\[
  (t,A)(t',B)=(t\,A(t'),\,AB),\qquad (t,A)^{-1}=(A^{-1}(t^{-1}),\,A^{-1}).
\]
Let $K$ be a maximal compact subgroup of $\Aut(N)$.
A discrete subgroup $\Gamma\subset N\rtimes K$ which acts freely on $N$ with compact quotient
is an \emph{almost-Bieberbach group},
and $\Gamma\backslash N$ is an \emph{infra-nilmanifold} \cite{Dek, LR-book}.
By the generalized Bieberbach theorems \cite{Aus},
$\Delta:=\Gamma\cap N$ is a uniform lattice of $N$, the group $F:=\Gamma/\Delta$ is finite,
and $\Delta\backslash N$ is a nilmanifold finitely covering $\Gamma\backslash N$.
Moreover, an isomorphism between almost-Bieberbach groups is induced by conjugation in $\Aff(N)$,
so that infra-nilmanifolds with isomorphic fundamental groups are affinely diffeomorphic
\cite{Aus, LR-book, Dek}.

\subsection{$S^1$-fibred nilBott towers}\label{subsec:tower}

Let $M=M_n$ be an $S^1$-fibred nilBott manifold as in Definition~\ref{def:tower}.

Conjugation in \eqref{eq:extension} defines a homomorphism
$\varphi\colon\pi_{i-1}\to\Aut(\Z)=\{\pm1\}$,
and the extension \eqref{eq:extension} is classified by an element of $H^2_\varphi(\pi_{i-1};\Z)$.
In particular, \eqref{eq:extension} induces a central extension $1\to\Z\to\tilde\Delta_i\to\tilde\Delta_{i-1}\to1$:
\[
  \begin{array}{ccccccccc}
    & & & & \tilde F_i & & \tilde F_{i-1} & & \\
    & & & & \uparrow & & \uparrow & & \\
    1 & \longrightarrow & \Z & \longrightarrow & \pi_i & \longrightarrow & \pi_{i-1} & \longrightarrow & 1\\
    & & \| & & \uparrow & & \uparrow & & \\
    1 & \longrightarrow & \Z & \longrightarrow & \tilde\Delta_i & \longrightarrow & \tilde\Delta_{i-1} & \longrightarrow & 1
  \end{array}
\]
Thus the fundamental group $\pi_i=\pi_1(M_i)$ of $M_i$ is virtually nilpotent and has a group extension
\begin{equation}\label{eq:hw-ext}
  1\longrightarrow\tilde\Delta_i\longrightarrow\pi_i\longrightarrow \tilde F_i\longrightarrow1,
\end{equation}
where $\tilde\Delta_i$ is a torsion-free finitely generated nilpotent subgroup of $\pi_i$
and $\tilde F_i=\pi_i/\tilde\Delta_i$ is a finite group.
By Mal'cev's theorem \cite{Mal}, there is a simply connected nilpotent Lie group $N_i$ containing $\tilde\Delta_i$ as a lattice,
and there is a sequence of simply connected nilpotent Lie groups
\begin{equation}\label{eq:groups}
  N=N_n\xrightarrow{q_n}N_{n-1}\xrightarrow{q_{n-1}}N_{n-2}\longrightarrow\cdots
  \xrightarrow{q_2}N_1=\R\xrightarrow{q_1}\{e\}.
\end{equation}
Each $q_i$ is the quotient map by a one-dimensional central subgroup $R_i\cong\R$ of $N_i$;
that is, there is a central extension
\begin{equation}\label{eq:central-ext}
  1\longrightarrow R_i\longrightarrow N_i\longrightarrow N_{i-1}\longrightarrow1.
\end{equation}
Here $R_i$ is the one-dimensional connected subgroup containing the fibre group $\Z$ of the central extension
$1\to\Z\to\tilde\Delta_i\to\tilde\Delta_{i-1}\to1$ as a uniform lattice,
that is, the Mal'cev closure of $\Z$ \cite[(3.6)]{Nak}.
Hence $R_i$ is determined by the sequence of fundamental groups $\pi_n\to\pi_{n-1}\to\cdots\to\pi_1$,
and is preserved under affine conjugation.

From now on, for $i=n$ we drop the index and write $\pi=\pi_n$, $N=N_n$, $\tilde\Delta=\tilde\Delta_n$ and $R=R_n$,
and we write $Z\cong\Z$ for the fibre group of the extension \eqref{eq:extension} for $i=n$.
In \cite[(3.4)]{Nak} it was shown that there is a faithful representation
$\rho\colon\pi\to N\rtimes K$, where $K$ is a maximal compact subgroup of $\Aut(N)$,
which is the identity on $\tilde\Delta$, and that $M$ is diffeomorphic to $\rho(\pi)\backslash N$.

Put $\Gamma=\rho(\pi)$, $\Delta:=\Gamma\cap N$ and $F:=\Gamma/\Delta$.
Here $\Delta$ is a discrete subgroup of $\Gamma$ containing $\tilde\Delta$, and $\Delta$ itself is a uniform lattice of $N$.
Moreover $[\Gamma:\Delta]\le[\Gamma:\tilde\Delta]=[\pi:\tilde\Delta]<\infty$, so $F$ is finite.
Hence $\Gamma$ is an almost-Bieberbach group in the sense of \S\ref{subsec:infranil}, with the short exact sequence
\begin{equation}\label{eq:GammaDeltaF}
  1\longrightarrow\Delta\longrightarrow\Gamma\longrightarrow F\longrightarrow1.
\end{equation}
Note furthermore that $Z=\rho(Z)\subset\tilde\Delta\subset\Delta$,
and that $Z$ is a normal subgroup of $\Gamma$, since it is the image under $\rho$ of the kernel of $\pi\to\pi_{n-1}$.

We now describe the product of $\Gamma$ and its action on $N$ in detail.
First, for the group law, choose a section $s\colon F\to\Gamma$ of $\Gamma\to F$.
Every element of $\Gamma$ is written uniquely as $(m,\alpha):=m\,s(\alpha)$ with $m\in\Delta$ and $\alpha\in F$,
and the group law is
\[
  (m,\alpha)(m',\beta)=\bigl(m\cdot\phi(\alpha)(m')\cdot f(\alpha,\beta),\ \alpha\beta\bigr).
\]
Here $f(\alpha,\beta)=s(\alpha)s(\beta)s(\alpha\beta)^{-1}\in\Delta$,
and $\phi\colon F\to\Aut(\Delta)$ is the conjugation by $s$, that is, $\phi(\alpha):=\mu(s(\alpha))$ with $\mu(g)(x)=g\,x\,g^{-1}$.

Next, for the action on $N$, writing $s(\alpha)=(\chi(\alpha),A_\alpha)\in N\rtimes K$, we have
\begin{equation}\label{eq:seifert}
  (m,\alpha)=\bigl(m\cdot\chi(\alpha),\ A_\alpha\bigr)\in N\rtimes K
\end{equation}
(\cite{LR-book}).
Therefore the element $(m,\alpha)\in\Gamma$ $(m\in\Delta,\ \alpha\in F)$ acts on $N$ by
\begin{equation}\label{eq:action}
  (m,\alpha)\,x=m\,\chi(\alpha)\cdot A_\alpha(x)\qquad(x\in N).
\end{equation}
Its translation part is $m\,\chi(\alpha)$, and its linear part $A_\alpha$ depends only on $\alpha$.

Note that conjugation by $s(\alpha)$ in $N\rtimes K$ preserves $N$ and restricts to $\phi(\alpha)$ on $\Delta$.
Hence $\phi$ extends to $F\to\Aut(N)$, which by abuse of notation we also denote by $\phi$;
the extension is unique, since $\Delta$ is a lattice of $N$.
Since $\phi(\alpha)(x)=s(\alpha)\,x\,s(\alpha)^{-1}$ in $N\rtimes K$, we have
\begin{equation}\label{eq:phiA}
  \phi(\alpha)(x)=\chi(\alpha)\,A_\alpha(x)\,\chi(\alpha)^{-1}\qquad(x\in N),
\end{equation}
that is, $A_\alpha=\mu(\chi(\alpha)^{-1})\circ\phi(\alpha)$.

\begin{lemma}\label{lem:phiR}
Let $\phi$, $F$, $\Delta$, $N$ and $R$ be as above.
For the extension $\phi\colon F\to\Aut(N)$ of $\phi\colon F\to\Aut(\Delta)$,
we have $\phi(\alpha)(R)=R$ for every $\alpha\in F$,
and $\phi(\alpha)(r)=\eps(\alpha)\,r$ for all $r\in R$, with $\eps(\alpha)\in\{\pm1\}$.
\end{lemma}

\begin{proof}
Since $Z$ is a normal subgroup of $\Gamma$, the automorphism $\phi(\alpha)=\mu(s(\alpha))$ restricts to an automorphism of $Z\cong\Z$.
As $\Aut(\Z)=\{\pm1\}$, there is $\eps=\eps(\alpha)\in\{\pm1\}$ with $\phi(\alpha)(z)=z^{\eps}$ for all $z\in Z$;
writing the abelian group $Z\subset R$ additively, this reads $\phi(\alpha)(z)=\eps z$.
Let $z_0=\exp(X_0)$ be a generator of $Z$, where $0\neq X_0\in\Lie(R)$ and $\Lie(R)=\R X_0$.
Then $\exp\bigl(d\phi(\alpha)\,X_0\bigr)=\phi(\alpha)(z_0)=\eps z_0=\exp(\eps X_0)$,
and since $N$ is a simply connected nilpotent Lie group, $\exp$ is injective, so $d\phi(\alpha)\,X_0=\eps X_0$.
We have $R=\{\exp(tX_0) : t\in\R\}$, and since $\phi(\alpha)$ is an automorphism of $N$,
$\phi(\alpha)(\exp tX_0)=\exp\bigl(t\,d\phi(\alpha)\,X_0\bigr)=\exp(\eps tX_0)$.
Hence $\phi(\alpha)(R)=R$, and writing $R$ additively via $\exp(tX_0)\leftrightarrow t$,
we get $\phi(\alpha)(r)=\eps r$ for $r\in R$.
\end{proof}

The following was shown in \cite[(3.7)--(3.9)]{Nak}.

\begin{proposition}\label{prop:tower}
Let $\rho\colon\pi\to N\rtimes K$ be the faithful representation, obtained above, of the fundamental group $\pi$ of $M$ into the group $N\rtimes K$ of affine transformations of $N$.
For each $j=1,\dots,n$, $\rho$ induces a faithful representation
$\rho_j\colon\pi_j\to N_j\rtimes\Aut(N_j)$ $(\rho_n=\rho)$ compatible with \eqref{eq:groups}.
Putting $\Gamma_j:=\rho_j(\pi_j)$ (so $\Gamma_n=\Gamma$), the following hold.
\begin{enumerate}[label=\textup{(\arabic*)}]
\item $\rho_j$ is the identity on $\tilde\Delta_j$. In particular, $\rho_j$ is the identity on the fibre group $\Z\subset\tilde\Delta_j$ of the extension \eqref{eq:extension} for $i=j$.
\item $\Gamma_j$ is an almost-Bieberbach group in the sense of \S\ref{subsec:infranil}, and $\Gamma_j\backslash N_j$ is diffeomorphic to $M_j$.
\item The projection $N_j\to N_{j-1}$ is equivariant with respect to the surjection $\Gamma_j\to\Gamma_{j-1}$, and induces the projection $M_j\to M_{j-1}$ of the tower.
\end{enumerate}
\end{proposition}

Hence the notation introduced so far and Lemma~\ref{lem:phiR} may be used for each $\Gamma_j\subset N_j\rtimes\Aut(N_j)$ in place of $\Gamma$.

\subsection{The holonomy group and the flag of ideals of the Lie algebra}\label{subsec:holflag}

Write $L_g(x)=g\,x$ for the left translation by $g\in N$.
By \eqref{eq:action}, the element $(m,\alpha)$ acts by $x\mapsto m\,\chi(\alpha)\,A_\alpha(x)$, that is, by $L_{m\chi(\alpha)}\circ A_\alpha$.
Its differential at $e$ is
\[
  d\bigl(L_{m\chi(\alpha)}\circ A_\alpha\bigr)_e=d\bigl(L_{m\chi(\alpha)}\bigr)_e\circ dA_\alpha ,
\]
and under the identification of $\n$ with the left-invariant vector fields,
$d(L_{m\chi(\alpha)})_e$ is the identity.
Thus the translation part does not contribute to the induced action on $\n$.
We write
\[
  d\alpha:=dA_\alpha\in\Aut(\n)\qquad(\alpha\in F).
\]

\begin{definition}
The \emph{holonomy group} of $\Gamma$ (or of $M=\Gamma\backslash N$) is
\[
  H:=\{\,d\alpha : \alpha\in F\,\}\subset\Aut(\n)\subset GL(\n).
\]
\end{definition}

\begin{lemma}\label{lem:FH}
The map $F\to H$, $\alpha\mapsto d\alpha$, is an isomorphism.
\end{lemma}

\begin{proof}
Since $f(\alpha,\beta)\in\Delta$ is a translation,
comparing the linear parts of both sides of
\[
  s(\alpha)\,s(\beta)=f(\alpha,\beta)\,s(\alpha\beta)
\]
gives $A_\alpha A_\beta=A_{\alpha\beta}$, and hence $d(\alpha\beta)=d\alpha\circ d\beta$.
The map is surjective by definition.
If $d\alpha=\id$, then $A_\alpha=\id$ because $\Aut(N)\cong\Aut(\n)$,
so $s(\alpha)=(\chi(\alpha),\id)$ lies in $\Gamma\cap N=\Delta$, that is, $\alpha=1$.
\end{proof}

In particular $H$ is a finite group.

Next we recall the flag of ideals of the Lie algebra $\Lie(N)=\n$ determined by the tower of $M\cong\Gamma\backslash N$.
The sequence \eqref{eq:groups} induces a sequence of surjective Lie algebra homomorphisms
\[
  \n=\Lie(N_n)\xrightarrow{p_n}\Lie(N_{n-1})\xrightarrow{p_{n-1}}\cdots\xrightarrow{p_2}\Lie(N_1)=\R\xrightarrow{p_1}0,
\]
where $p_i=dq_i$.
For $j=0,\dots,n$, put
\[
  p_{(j)}:=p_{j+1}\circ\cdots\circ p_n\colon\n\longrightarrow\Lie(N_j);
\]
this is the differential of the projection $N\to N_j$ (with $p_{(n)}=\id$ and $\Lie(N_0)=0$).

\begin{definition}\label{def:flag}
For $k=1,\dots,n+1$, put
\[
  \n_k:=\ker p_{(k-1)},
\]
the Lie algebra of the kernel of $N\to N_{k-1}$.
We call $\{\n_k\}$ the \emph{flag} of the tower.
A basis $x_1,\dots,x_n$ of $\n$ is said to be \emph{adapted to the flag} if $\n_k=\langle x_k,\dots,x_n\rangle$ for all $k$.
\end{definition}

Each $\n_k$ is an ideal of $\n$, and
\[
  \n=\n_1\supset\n_2\supset\cdots\supset\n_n\supset\n_{n+1}=0,\qquad \dim\n_k=n-k+1.
\]
The map $N\to N_k$ maps the kernel of $N\to N_{k-1}$ onto the kernel $R_k$ of $N_k\to N_{k-1}$.
Hence $p_{(k)}$ induces an isomorphism
\[
  \n_k/\n_{k+1}\cong\Lie(R_k).
\]
In particular $\n_n=\Lie(R_n)$.
Since the $\n_k$ are nested and $\dim\n_k/\n_{k+1}=1$, a basis adapted to the flag exists.
For such a basis, $p_{(k)}(x_k)$ spans $\Lie(R_k)$, that is,
the vector $x_k$ is tangent to the fibre of the $k$-th stage $M_k\to M_{k-1}$.
In particular $x_n$ is tangent to the fibre of $M_n\to M_{n-1}$,
and $x_1$ is tangent to the base circle $M_1$.

Each step in \eqref{eq:groups} is a central extension of Lie groups.
To pass from centrality in the group to centrality in the Lie algebra,
we use the following elementary lemma.

\begin{lemma}\label{lem:nilp-fixed}
Let $V$ be a finite-dimensional real vector space, $T\in\operatorname{End}(V)$ nilpotent and $v\in V$.
If $\exp(T)\,v=v$, then $Tv=0$.
\end{lemma}

\begin{proof}
Suppose $v\neq0$ and let $m\ge1$ be minimal with $T^mv=0$.
The vectors $v,Tv,\dots,T^{m-1}v$ are linearly independent:
if $\sum_{i\ge j}c_iT^iv=0$ with $c_j\neq0$, applying $T^{m-1-j}$ gives $c_jT^{m-1}v=0$, a contradiction.
Now $\exp(T)v=v$ reads $\sum_{i=1}^{m-1}\frac1{i!}T^iv=0$,
which is a nontrivial linear relation among $Tv,\dots,T^{m-1}v$ unless $m=1$.
Hence $m=1$, that is, $Tv=0$.
\end{proof}

\begin{lemma}\label{lem:central}
Let $N$ be a connected and simply connected nilpotent Lie group and $x\in\n$.
If $\exp(x)$ lies in the centre of $N$, then $x$ lies in the centre of $\n$.
\end{lemma}

\begin{proof}
Let $Y\in\n$ and $g=\exp Y$. Since $\exp(x)$ is central, $\exp(\Ad(g)\,x)=g\exp(x)g^{-1}=\exp(x)$, and since $\exp$ is injective, $\exp(\ad Y)\,x=\Ad(g)\,x=x$.
As $\ad Y$ is nilpotent, Lemma~\ref{lem:nilp-fixed} gives $[Y,x]=0$.
\end{proof}

Summarizing, the flag of the tower has the following properties.

\begin{proposition}\label{prop:flag}
Let $\{\n_k\}$ be the flag of the tower. Then the following hold.
\begin{enumerate}[label=\textup{(\arabic*)}]
\item Each $\n_k$ is an ideal of $\n$ with $\dim\n_k=n-k+1$.
  The map $p_{(k)}$ induces an isomorphism $\n_k/\n_{k+1}\cong\Lie(R_k)$; in particular $\n_n=\Lie(R_n)$.
\item $[\n,\n_k]\subset\n_{k+1}$ for all $k$.
  Hence the structure constants $[x_i,x_j]=\sum_kc_{ij}^kx_k$ with respect to a basis $x_1,\dots,x_n$ adapted to the flag satisfy
  \[
    c_{ij}^k\neq0\ \Longrightarrow\ k>\max(i,j).
  \]
\end{enumerate}
\end{proposition}

\begin{proof}
Part~(1) was shown above.
We prove~(2). Applying Lemma~\ref{lem:central} to $R_k\subset N_k$ at each stage,
we see that $\Lie(R_k)$ is contained in the centre of $\Lie(N_k)$.
Since $p_{(k)}$ is a surjective Lie algebra homomorphism with $p_{(k)}(\n_k)=\Lie(R_k)$,
we have $p_{(k)}([\n,\n_k])=[\Lie(N_k),\Lie(R_k)]=0$.
As $\ker p_{(k)}=\n_{k+1}$, we get $[\n,\n_k]\subset\n_{k+1}$.
If $i\le j$, then $x_j\in\n_j$, so $[x_i,x_j]\in\n_{j+1}=\langle x_{j+1},\dots,x_n\rangle$,
and hence $c_{ij}^k\neq0$ implies $k>j=\max(i,j)$.
\end{proof}

Since $R$ is central in $N$ by \eqref{eq:central-ext}, Lemma~\ref{lem:phiR} and \eqref{eq:phiA} give the following.

\begin{lemma}\label{lem:top}
Suppose that $M$ is diffeomorphic to an infra-nilmanifold $\Gamma\backslash N$,
and let $x_1,\dots,x_n$ be a basis adapted to the flag $\{\n_k\}$ of the tower.
Let $\eps(\alpha)$ be as in Lemma~\ref{lem:phiR}.
Then, for every $\alpha\in F$, we have $A_\alpha=\phi(\alpha)$ on $R$, and $d\alpha\,x_n=\eps(\alpha)\,x_n$.
\end{lemma}

Here $\langle x_n\rangle=\n_n=\Lie(R_n)$ (Proposition~\ref{prop:flag}\,(1)).

\section{Proof of Theorem~\ref{thm:A}}\label{sec:proof}

From now on, unless otherwise stated, $M=M_n$ is an $n$-dimensional $S^1$-fibred nilBott manifold diffeomorphic to $\Gamma\backslash N$,
and $N$, $\Delta$, $\Gamma$, $F$, $s$, $\phi$, $\chi$, $A_\alpha$, $R$ and $Z$ are as in \S\ref{sec:prelim}.

We first prove a lemma, and show in Proposition~\ref{prop:holonomy} that the holonomy group is isomorphic to $(\Z/2)^s$.
Next we diagonalize the holonomy simultaneously in Proposition~\ref{prop:diagonal}, and finally we prove Theorem~\ref{thm:A}.

By Proposition~\ref{prop:tower}, Lemma~\ref{lem:top} holds not only for $M=M_n$ but for every $M_j=\Gamma_j\backslash N_j$ $(j=1,2,\dots,n)$ in the tower.
By Lemmas~\ref{lem:phiR} and~\ref{lem:top}, each $A_\alpha$ preserves $R=\ker q_n$
and therefore induces an automorphism $\bar A_\alpha\in\Aut(N_{n-1})$ with $q_n\circ A_\alpha=\bar A_\alpha\circ q_n$.
Let $\gamma=(m,\alpha)\in\Gamma$ and put $t=m\,\chi(\alpha)$.
Then $q_n(\gamma x)=q_n(t)\,\bar A_\alpha\bigl(q_n(x)\bigr)$ for $x\in N$, that is,
the action \eqref{eq:action} of $\gamma$ on $N$ covers the affine transformation
\[
  \bigl(q_n(t),\,\bar A_\alpha\bigr)
  =\bigl(q_n(m)\cdot q_n(\chi(\alpha)),\ \bar A_\alpha\bigr)
  \in N_{n-1}\rtimes\Aut(N_{n-1}).
\]
This is the formula \cite[(3.8)]{Nak}, and the group of these affine transformations is $\Gamma_{n-1}$ (Proposition~\ref{prop:tower}).

Repeating this, we examine the linear parts of the surjections $\Gamma_j\to\Gamma_{j-1}$ of Proposition~\ref{prop:tower}.
For $\alpha\in F$ let $A^{(j)}_\alpha\in\Aut(N_j)$ be the automorphism induced by $A_\alpha$,
so that $A^{(n)}_\alpha=A_\alpha$ and $q_j\circ A^{(j)}_\alpha=A^{(j-1)}_\alpha\circ q_j$;
it is the linear part of the image in $\Gamma_j$ of any $(m,\alpha)\in\Gamma$.
Put $d_j\alpha:=dA^{(j)}_\alpha\in\Aut(\Lie(N_j))$, so that $d_n\alpha=d\alpha$.
Differentiating at $e$ gives $p_j\circ d_j\alpha=d_{j-1}\alpha\circ p_j$.
Hence
\begin{equation}\label{eq:descent}
  p_{(j)}\circ d\alpha=d_j\alpha\circ p_{(j)}\colon\n\longrightarrow\Lie(N_j)\qquad(1\le j\le n).
\end{equation}

The following lemma is an elementary fact on unipotent maps.

\begin{lemma}\label{lem:unipotent}
Let $u\in GL(V)$ be a unipotent linear map of a finite-dimensional real vector space $V$.
If $u$ has finite order, then $u=\id$.
\end{lemma}

\begin{proof}
Write $u=\id+T$ with $T$ nilpotent, and suppose $T\neq0$.
Let $r\ge1$ be the largest integer with $T^r\neq0$.
If $u^m=\id$ with $m\ge1$, then
$mT+\binom m2T^2+\cdots+\binom mmT^m=0$.
Multiplying by $T^{r-1}$ kills all terms but the first and gives $mT^r=0$, a contradiction.
\end{proof}

\begin{proposition}\label{prop:holonomy}
The holonomy group $H$ of $M$ satisfies $H\cong(\Z/2)^s$ for some $0\le s\le n-1$.
More precisely, the following hold.
\begin{enumerate}[label=\textup{(\arabic*)}]
\item Let $h=d\alpha\in H$ $(\alpha\in F)$. Then for $k=1,\dots,n$, $h(\n_k)=\n_k$,
  and $h$ acts on $\n_k/\n_{k+1}$ by a sign $\eps_k(\alpha)\in\{\pm1\}$, with $\eps_1(\alpha)=1$.
  In other words, the matrix of $h$ with respect to an adapted basis $x_1,\dots,x_n$ of the Lie algebra $\n$
  (whose $k$-th column is the coordinate vector of $h\,x_k$) is a lower triangular matrix of the form
  \[
    h=\begin{pmatrix}
      1      &                &        &                \\
      *      & \eps_2(\alpha) &        &                \\
      \vdots & \ddots         & \ddots &                \\
      *      & \cdots         & *      & \eps_n(\alpha)
    \end{pmatrix}.
  \]
\item Each $\eps_k\colon F\to\{\pm1\}$ is a homomorphism, and
  \[
    \bar\eps=(\eps_2,\dots,\eps_n)\colon F\longrightarrow\{\pm1\}^{n-1}
  \]
  is injective.
\end{enumerate}
\end{proposition}

\begin{proof}
In the $S^1$-fibred nilBott tower
\[
  M=M_n\longrightarrow M_{n-1}\longrightarrow\cdots\longrightarrow M_2\longrightarrow M_1=S^1\longrightarrow\{\mathrm{pt}\},
\]
let $M_k\cong\Gamma_k\backslash N_k$ (Proposition~\ref{prop:tower}).
Fix $\alpha\in F$.
By Lemma~\ref{lem:top}, $d\alpha\,x_n=\eps(\alpha)\,x_n$; put $\eps_n(\alpha):=\eps(\alpha)\in\{\pm1\}$.

Fix $k\in\{1,\dots,n-1\}$.
Put $y_k:=p_{(k)}(x_k)\in\Lie(R_k)\subset\Lie(N_k)$, where $R_k$ is the one-dimensional central subgroup of $N_k$ in \eqref{eq:central-ext}.
Note that, since $x_k\in\n_k\setminus\n_{k+1}$, the vector $y_k$ spans the one-dimensional $\Lie(R_k)$ (Proposition~\ref{prop:flag}\,(1)).
We show that, for some $\eps_k(\alpha)\in\{\pm1\}$,
\begin{equation}\label{eq:triangular}
  d\alpha\,x_k\equiv\eps_k(\alpha)\,x_k\pmod{\n_{k+1}},\qquad\eps_1(\alpha)=1
\end{equation}
holds.
Since $M_k\cong\Gamma_k\backslash N_k$ is an $S^1$-fibred nilBott manifold, and the linear part of the image in $\Gamma_k$ of $(m,\alpha)\in\Gamma$ is $A^{(k)}_\alpha$,
Lemma~\ref{lem:top} gives
\begin{equation}\label{eq:top-k}
  d_k\alpha\,y_k=\eps_k(\alpha)\,y_k\qquad(\eps_k(\alpha)\in\{\pm1\}).
\end{equation}
By \eqref{eq:descent} we have $p_{(k)}(d\alpha\,x_k)=d_k\alpha\,y_k$, and since $\ker p_{(k)}=\n_{k+1}$,
\eqref{eq:top-k} and \eqref{eq:triangular} are equivalent.

By descending induction on $k$, \eqref{eq:triangular} gives $d\alpha(\n_k)\subset\n_k$,
and equality holds since $d\alpha$ is injective.
Then \eqref{eq:triangular} says that $d\alpha$ acts on $\n_k/\n_{k+1}=\langle x_k\rangle$ by $\eps_k(\alpha)$.
If $k=1$, then $N_1=\R$, and $\Gamma_1$ acts freely on $\R$ with quotient $M_1=S^1$.
The automorphism $A^{(1)}_\alpha$ of $\R$ has finite order, since $F$ is finite; hence $A^{(1)}_\alpha=\pm1$.
An element of $\Gamma_1$ with linear part $-1$ acts by $x\mapsto b-x$ for some $b\in\R$, and fixes $b/2$.
Hence $A^{(1)}_\alpha=1$, and $d_1\alpha\,y_1=y_1$; that is, \eqref{eq:triangular} holds with $\eps_1(\alpha)=1$.
This proves (1).

By Lemma~\ref{lem:FH}, $d(\alpha\beta)=d\alpha\circ d\beta$.
As the diagonal entries of a product of lower triangular matrices are the products of the diagonal entries,
each $\eps_k\colon F\to\{\pm1\}$ is a homomorphism.
If $\bar\eps(\alpha)=(1,\dots,1)$, then by (1)
$d\alpha$ is lower triangular with all diagonal entries $1$, that is, unipotent.
Since $F$ is finite, Lemma~\ref{lem:unipotent} gives $d\alpha=\id$, and hence $\alpha=1$ by Lemma~\ref{lem:FH}.
Thus $\bar\eps$ is injective. This proves (2).

Therefore $F$ is isomorphic to a subgroup of $\{\pm1\}^{n-1}\cong(\Z/2)^{n-1}$,
that is, $F\cong(\Z/2)^s$ with $0\le s\le n-1$.
Together with Lemma~\ref{lem:FH}, this gives $H\cong F\cong(\Z/2)^s$.
\end{proof}

Via the isomorphism $F\cong H$, $\alpha\mapsto d\alpha$, of Lemma~\ref{lem:FH},
we also regard $\eps_k$ as a homomorphism on $H$; that is, for $h=d\alpha\in H$ we put $\eps_k(h)=\eps_k(d\alpha)=\eps_k(\alpha)$.

\begin{remark}\label{rem:signs}
Thus $\eps_k(\alpha)$ records whether $\alpha$ reverses the fibre of the $k$-th stage $M_k\to M_{k-1}$.
The sign $\eps_1$ corresponds to the base circle $M_1$, which is never reversed.
\end{remark}

Next we diagonalize the holonomy simultaneously.

\begin{proposition}\label{prop:diagonal}
There is a basis $x_1',\dots,x_n'$ of $\n$ with $\n_k=\langle x_k',\dots,x_n'\rangle$ for all $k$ such that
$h\,x_k'=\eps_k(h)\,x_k'$ for all $h\in H$ and all $k$.
\end{proposition}

\begin{proof}
Let each $h\in H$ be the lower triangular matrix of Proposition~\ref{prop:holonomy}\,(1) with respect to an adapted basis $x_1,\dots,x_n$.
For each $k$ put
\[
  x_k':=\frac1{|H|}\sum_{h\in H}\eps_k(h)\,h(x_k).
\]
By Proposition~\ref{prop:holonomy}\,(1), $h(x_k)\equiv\eps_k(h)\,x_k\bmod\n_{k+1}$,
so $\eps_k(h)\,h(x_k)\equiv x_k$ and hence $x_k'\equiv x_k\bmod\n_{k+1}$.
Thus $\n_k=\langle x_k',\dots,x_n'\rangle$ for all $k$.
For $g\in H$, using that $\eps_k$ is a homomorphism with values in $\{\pm1\}$ and that $\eps_k(g)^2=1$, we obtain
\[
  g\,x_k'=\frac1{|H|}\sum_{h\in H}\eps_k(h)\,(gh)(x_k)
  =\eps_k(g)\,\frac1{|H|}\sum_{h\in H}\eps_k(gh)\,(gh)(x_k)
  =\eps_k(g)\,x_k'. \qedhere
\]
\end{proof}

Combining these, we prove Theorem~\ref{thm:A}.

\begin{restatement}{Theorem~\ref{thm:A}}
Let $M$ be an $n$-dimensional $S^1$-fibred nilBott manifold.
\begin{enumerate}[label=\textup{(\arabic*)}]
\item There is a basis $x_1,\dots,x_n$ of $\n$ adapted to the flag
  such that every $h\in H$ acts diagonally:
  $h\,x_k=\eps_k(h)\,x_k$ with $\eps_k(h)\in\{\pm1\}$.
  Moreover $\eps_1\equiv1$.
\item $H\cong\Gamma/\Delta\cong(\Z/2)^s$ for some $0\le s\le n-1$.
\item Write $[x_i,x_j]=\sum_k c_{ij}^k\,x_k$.
  If $c_{ij}^k\neq0$, then $k>\max(i,j)$ and $\eps_i\eps_j=\eps_k$ as characters of $H$.
\end{enumerate}
\end{restatement}

\begin{proof}
Part~(1) follows from Propositions~\ref{prop:diagonal} and~\ref{prop:holonomy}\,(1),
and part~(2) is Proposition~\ref{prop:holonomy}.
For part~(3), replace $x_1,\dots,x_n$ by the basis of Proposition~\ref{prop:diagonal}.
The condition $k>\max(i,j)$ holds for every basis adapted to the flag, by Proposition~\ref{prop:flag}\,(2).
Since each $h\in H$ is a Lie algebra automorphism,
\[
  \sum_k c_{ij}^k\,\eps_k(h)\,x_k=h[x_i,x_j]=[h\,x_i,h\,x_j]=\eps_i(h)\eps_j(h)\sum_kc_{ij}^k\,x_k .
\]
Comparing the coefficients of $x_k$ gives $c_{ij}^k\bigl(\eps_k(h)-\eps_i(h)\eps_j(h)\bigr)=0$ for all $h\in H$,
which proves~(3).
\end{proof}

\begin{remark}
In a diagonal adapted basis, $x_k$ is tangent to the fibre $S^1$ of the $k$-th stage $M_k\to M_{k-1}$;
in particular $x_n$ is tangent to the fibre of the top stage $M_n\to M_{n-1}$,
and $x_1$ is tangent to the base circle $M_1=S^1$.
The structure data $(c,\eps)$ depends on the choice of a diagonal adapted basis;
for instance, rescaling $x_k\mapsto\lambda_kx_k$ $(\lambda_k\in\R^\times)$ changes $c$.
\end{remark}

\begin{remark}
For finite type, Theorem~\ref{thm:A}\,(2) recovers \cite[Proposition~3.3]{Nak},
with the sharper bound $s\le n-1$ coming from $\eps_1\equiv1$.
For example, for the Klein bottle ($n=2$) the holonomy group is $\Z/2$, generated by $\mathrm{diag}(1,-1)$
in the basis $(x_1,x_2)$; the fibre is reversed and the base circle is not.
\end{remark}

\section{Realization}\label{sec:realization}

In this section we prove Theorem~\ref{thm:B} and Corollary~\ref{cor:C}.
Theorem~\ref{thm:B} constructs a manifold from a pair $(c,\eps)$.

\begin{restatementdef}{Definition~\ref{def:admissible}}
Let $H\subset\{1\}\times\{\pm1\}^{n-1}$ be a subgroup,
let $\eps_k(h)$ denote the $k$-th coordinate of $h\in H$, and put $\eps=(\eps_1,\dots,\eps_n)$.
Let $c=(c_{ij}^k)_{1\le i,j,k\le n}$ be real numbers with $c_{ji}^k=-c_{ij}^k$.
The pair $(c,\eps)$ is called an \emph{admissible pair for $H$} if the following hold:
\begin{enumerate}[label=\textup{(\roman*)}]
\item $c$ satisfies the Jacobi identity;
\item $c_{ij}^k\neq0$ implies $k>\max(i,j)$;
\item $c_{ij}^k\neq0$ implies $\eps_i(h)\eps_j(h)=\eps_k(h)$ for all $h\in H$.
\end{enumerate}
\end{restatementdef}

We also recall what a diagonal adapted basis means;
for the flag $\{\n_k\}$ of the tower and bases adapted to it, see Definition~\ref{def:flag}.
For an $S^1$-fibred nilBott manifold $M=\Gamma\backslash N$, let $H\subset\Aut(\n)$ be its holonomy group.
A basis $x_1,\dots,x_n$ of $\n$ is a \emph{diagonal adapted basis} if it satisfies the following two conditions:
\begin{enumerate}[label=\textup{(\arabic*)}]
\item it is adapted to the flag $\{\n_k\}$ of the tower (Definition~\ref{def:flag});
\item each $x_k$ is an eigenvector of the holonomy: there are maps $\eps_k\colon H\to\{\pm1\}$
  such that $h\,x_k=\eps_k(h)\,x_k$ for all $h\in H$ and all $k$.
\end{enumerate}

By Theorem~\ref{thm:A}, for every $S^1$-fibred nilBott manifold, the structure data
defined with respect to a diagonal adapted basis is an admissible pair for its holonomy group $H$.
Theorem~\ref{thm:B} is a converse for rational $c$.

In \S\ref{subsec:proofB} we prove Theorem~\ref{thm:B}.
In \S\ref{subsec:converse} we prove its converse, Proposition~\ref{prop:converse}, and deduce Corollary~\ref{cor:C}.

\subsection{Proof of Theorem~\ref{thm:B}}\label{subsec:proofB}

\begin{restatement}{Theorem~\ref{thm:B}}
Let $H\subset\{1\}\times\{\pm1\}^{n-1}$ be a subgroup, and let $(c,\eps)$ be an admissible pair for $H$
with $c_{ij}^k\in\Q$ for all $i,j,k$.
Then there exists an $S^1$-fibred nilBott manifold whose structure data with respect to some diagonal adapted basis is $(c,\eps)$.
\end{restatement}

\begin{proof}
By condition~(i), $[x_i,x_j]=\sum_kc_{ij}^kx_k$ defines a Lie algebra $\n$ with basis $x_1,\dots,x_n$,
which is nilpotent by condition~(ii).
Let $N$ be the simply connected nilpotent Lie group with Lie algebra $\n$.
Let $H$ act on $\n$ by $h\,x_k=\eps_k(h)\,x_k$; by condition~(iii), each $h\in H$ is an automorphism of $\n$.
Thus $c$ is the set of structure constants of $\n$ with respect to the basis $x_1,\dots,x_n$,
and $\eps$ gives the signs by which $H$ acts on this basis.
By condition~(ii), each $\n_k=\langle x_k,\dots,x_n\rangle$ is an ideal, and $x_k$ is central modulo $\n_{k+1}$.
Since $h$ is diagonal, it preserves every $\n_k$.
We identify $h$ with the automorphism of $N$ it integrates to.
Put $N_{(k)}=\exp\n_k$, and $N_j=N/N_{(j+1)}$ for $j=1,\dots,n$.
Each $N_j$ is a simply connected nilpotent Lie group, and we have the sequence of quotient maps
\begin{equation}\label{eq:quot-seq}
  N=N_n\xrightarrow{q_n}N_{n-1}\xrightarrow{q_{n-1}}N_{n-2}\longrightarrow\cdots
  \xrightarrow{q_3}N_2\xrightarrow{q_2}N_1=\R .
\end{equation}
The kernel $R_j:=\ker q_j$ of each $q_j$ is the image of $\exp(\R x_j)$;
since $x_j$ is central modulo $\n_{j+1}$, it is a one-dimensional central subgroup of $N_j$.

We construct a subgroup $\Gamma\subset N\rtimes H$
and show that $M=\Gamma\backslash N$ is an $S^1$-fibred nilBott manifold with structure data $(c,\eps)$.

First, consider the coordinates of the second kind
\[
  \psi(t_1,\dots,t_n)=\exp(t_1x_1)\exp(t_2x_2)\cdots\exp(t_nx_n).
\]
Since each $\n_k$ is an ideal, the following hold.
\begin{itemize}
\item $\psi\colon\R^n\to N$ is a diffeomorphism.
\item $\psi(\{t:t_1=\dots=t_{k-1}=0\})=N_{(k)}$.
\item The first $j$ coordinates $(t_1,\dots,t_j)$ are coordinates of the second kind on $N_j=N/N_{(j+1)}$
  with respect to the images of $x_1,\dots,x_j$.
\end{itemize}
By the Baker--Campbell--Hausdorff formula \cite[\S1.2]{CG}, the group law and the inverse take the form
\[
  \psi(t)\psi(t')=\psi\bigl(t+t'+P(t,t')\bigr),\qquad \psi(t)^{-1}=\psi\bigl(-t+Q(t)\bigr),
\]
where $P$ and $Q$ are power series whose coefficients are polynomials in the $c_{ij}^k$ with rational coefficients.
Now, since $\n$ is nilpotent, $P$ and $Q$ are finite sums, that is, polynomials.
Moreover, since $c_{ij}^k\in\Q$ by assumption, the coefficients of $P$ and $Q$ are rational.
Furthermore, every monomial of $P$ and of $Q$ has degree at least~$2$.
Indeed, $P(t,0)=P(0,t')=0$,
and $Q$ has no linear term, because $\psi(t)^{-1}=\psi(-t)$ whenever $t$ has only one nonzero entry.

Let $\delta$ be the maximal degree of the monomials of $P$ and $Q$,
and let $\kappa$ be a common denominator of their coefficients
(if $P=Q=0$, put $\delta=\kappa=1$).
Put $D=2^{\delta+1}\kappa$.
Consider a monomial of degree $\delta_0$, where $2\le\delta_0\le\delta$, with coefficient $\eta/\kappa'$ ($\eta\in\Z$, $\kappa'\mid\kappa$).
Evaluated at $t,t'\in\frac D2\Z^n$, it takes values in
\[
  \frac{\eta}{\kappa'}\Bigl(\frac D2\Bigr)^{\delta_0}\Z
  =D\cdot\eta\cdot\frac{\kappa^{\delta_0-1}}{\kappa'}\cdot2^{(\delta+1)(\delta_0-1)-\delta_0}\,\Z\subset D\Z .
\]
The inclusion holds because $\kappa'\mid\kappa$, and because
$(\delta+1)(\delta_0-1)-\delta_0\ge(\delta_0+1)(\delta_0-1)-\delta_0=\delta_0^2-\delta_0-1\ge1$.
Hence
\begin{equation}\label{eq:integral}
  P\bigl(\tfrac D2\Z^n,\tfrac D2\Z^n\bigr)\subset D\Z^n,\qquad Q\bigl(\tfrac D2\Z^n\bigr)\subset D\Z^n .
\end{equation}
Put
\[
  L=\psi(D\Z^n),\qquad L_{1/2}=\psi\bigl(\tfrac D2\Z^n\bigr).
\]
Then, by \eqref{eq:integral}, $L$ and $L_{1/2}$ are discrete subgroups of $N$.
Moreover, left multiplication by $\exp(Dx_k)\in L$ leaves $t_1,\dots,t_{k-1}$ unchanged and shifts $t_k$ by $D$; applying this for $k=1,\dots,n$ in turn shows that the compact set $\psi([0,D]^n)$ meets every coset $Lg$ of~$L$. Hence $L$ is a uniform lattice.

Since each $h\in H$ acts by $h(\psi(t))=\psi(\eps_1(h)t_1,\dots,\eps_n(h)t_n)$,
$L$ and $L_{1/2}$ are $H$-invariant, and the homomorphism
\[
  \varpi\colon L_{1/2}\to(\tfrac D2\Z/D\Z)^n\cong(\Z/2)^n,\qquad \psi(t)\mapsto t\bmod D\Z^n,
\]
satisfies $\varpi\circ h=\varpi$.

Next, for $1\neq h\in H$ put $\supp h=\{k:\eps_k(h)=-1\}\subset\{2,\dots,n\}$.
Call $\piv(h)=\min\supp h$ the \emph{pivot} of $h$.
Identify $\{\pm1\}^{n-1}$ with $\mathbb{F}_2^{\,n-1}$.
By Gaussian elimination, $H$ has a basis $v_1,\dots,v_s$ whose pivots $\ell_a:=\piv(v_a)$ are pairwise distinct.
Then for $1\neq h=\prod_{a\in I}v_a$ ($I\neq\emptyset$),
\begin{equation}\label{eq:pivot}
  \piv(h)=\min_{a\in I}\ell_a .
\end{equation}
Put $\nu_a=\ell_a-1$.
Since $\eps_1\equiv1$, we have $\nu_a\in\{1,\dots,n-1\}$, and the $\nu_a$ are pairwise distinct.
Let $\sigma\colon H\to(\Z/2)^n$ be the homomorphism with $\sigma(v_a)=e_{\nu_a}$, the $\nu_a$-th unit vector.
Thus $\sigma\bigl(\prod_{a\in I}v_a\bigr)=\sum_{a\in I}e_{\nu_a}$.
By \eqref{eq:pivot}, if $h\neq1$ and $\nu=\piv(h)-1$, then
\begin{equation}\label{eq:sigma}
  \text{the $\nu$-th component of }\sigma(h)\text{ is }1 .
\end{equation}

With these preparations, define
\[
  \Gamma=\bigl\{(g,h)\in L_{1/2}\rtimes H:\ \varpi(g)=\sigma(h)\bigr\}.
\]
Let $(g,h),(g',h')\in\Gamma$.
Since $(g,h)(g',h')=(g\,h(g'),hh')$ and $(g,h)^{-1}=(h^{-1}(g^{-1}),h^{-1})$, and
\begin{align*}
  \varpi\bigl(g\,h(g')\bigr)&=\varpi(g)+\varpi(h(g'))=\varpi(g)+\varpi(g')=\sigma(h)+\sigma(h')=\sigma(hh'),\\
  \varpi\bigl(h^{-1}(g^{-1})\bigr)&=\varpi(g^{-1})=-\varpi(g)=-\sigma(h)=\sigma(h^{-1}),
\end{align*}
$\Gamma$ is a subgroup.
It contains $L\times\{1\}$ and the elements
\[
  \gamma_a=\bigl(\exp(\tfrac D2x_{\nu_a}),\,v_a\bigr)\qquad(a=1,\dots,s).
\]
Hence the projection $\Gamma\to H$ is onto, and its kernel is
$\Gamma\cap N=\{g\in L_{1/2}:\varpi(g)=0\}=L$.
Therefore $\Gamma/(\Gamma\cap N)\cong H$, and $H$ acts on $\n$ diagonally with signs $\eps$.

For $j=1,\dots,n$, let $\Gamma_j$ be the image of $\Gamma$ in $N_j\rtimes\Aut(N_j)$.
This is well defined, since every $h\in H$ is diagonal and hence preserves each $N_{(k)}$.
The projections give surjective homomorphisms $\Gamma_j\to\Gamma_{j-1}$, $\gamma\mapsto\bar\gamma$,
with $q_j(\gamma x)=\bar\gamma\,q_j(x)$.
We show that the quotients $M_j:=\Gamma_j\backslash N_j$ $(j=1,\dots,n)$ form an $S^1$-fibred nilBott tower.
To this end, we show the following for each $j$:
\begin{enumerate}[label=\textup{(\alph*)}]
\item $\Gamma_j$ acts properly discontinuously and freely on $N_j$ with compact quotient;
\item for $j\ge2$, the kernel of $\Gamma_j\to\Gamma_{j-1}$ consists of left translations by elements of $R_j$,
  and is infinite cyclic.
\end{enumerate}

We first prove (a).
In the coordinates $(t_1,\dots,t_j)$ on $N_j$, the image of $L$ is $D\Z^j$ and the image of $L_{1/2}$ is $(\frac D2\Z)^j$.
Let $H_j$ be the finite group of automorphisms of $N_j$ induced by $H$.
Then $\Gamma_j$ lies in the discrete group $\bar L_{1/2}\rtimes H_j$, where $\bar L_{1/2}$ is the image of $L_{1/2}$.
Moreover, $\Gamma_j$ contains the uniform lattice $\bar L$, the image of $L$, with index at most $|H|$.
The group $N_j\rtimes H_j$ preserves a left-invariant metric (average one over $H_j$),
so it acts properly on $N_j$.
Hence $\Gamma_j$ acts properly discontinuously and cocompactly on $N_j$.

We show freeness. Let $(g,h)\in\Gamma$ with $h\neq1$, and put $\ell=\piv(h)$.
Write $g=\psi(t)$ and regard $h$ as acting on the coordinates $t$ (so that $h(\psi(t))=\psi(h\,t)$).
By the definition of the pivot and \eqref{eq:sigma},
\[
  t=\begin{pmatrix} t_1\\ \vdots\\ t_{\ell-1}\\ \hline t_\ell\\ \vdots\\ t_n\end{pmatrix},
  \quad t_{\ell-1}\equiv\tfrac D2 \pmod D,
  \qquad
  h=\left(\begin{array}{c|c}
     I_{\ell-1} & 0\\ \hline
     0 & \begin{matrix}-1 & & \\ & \ddots & \\ & & \eps_n(h)\end{matrix}
  \end{array}\right).
\]
The image in $N_{\ell-1}=N/N_{(\ell)}$ is given by the upper blocks $(t_1,\dots,t_{\ell-1})$ and $I_{\ell-1}$,
so $(g,h)$ acts on $N_{\ell-1}$ as the left translation by the image of $g$,
and this image is not the identity since $t_{\ell-1}\neq0$. Hence this translation has no fixed point.
In other words, even an element with nontrivial holonomy acts, after projecting to $N_{\ell-1}$, as a nontrivial translation.

Let $\bar\gamma=(\bar g,\bar h)\in\Gamma_j$ be the image of $(g,h)\in\Gamma$, and suppose $\bar\gamma\neq\id$.
If $\bar h=\id$, then $\bar\gamma$ is a nontrivial left translation.
If $\bar h\neq\id$, then $\ell=\piv(h)\le j$, and through the equivariant projection $N_j\to N_{\ell-1}$
the action of $\bar\gamma$ descends to the fixed-point-free action above.
In either case $\bar\gamma$ has no fixed point, so $\Gamma_j$ acts freely, and (a) holds.

Next we prove (b). Let $j\ge2$, and let $\bar x_j$ be the image of $x_j$ in the Lie algebra of $N_j$.
Let $\bar\gamma=(\bar g,\bar h)\in\Gamma_j$ be the image of $(g,h)\in\Gamma$,
and suppose that it lies in the kernel of $\Gamma_j\to\Gamma_{j-1}$, that is, it acts trivially on $N_{j-1}$.
Writing $\bar g=\psi(s)$ in the coordinates on $N_j$, we have
\[
  s=\begin{pmatrix}0\\ \vdots\\ 0\\ \hline a\end{pmatrix},\qquad
  \bar h=\left(\begin{array}{c|c} I_{j-1}&0\\ \hline 0&\eps_j(h)\end{array}\right).
\]
That is, $\bar g=\exp(a\bar x_j)\in R_j$.
If $\eps_j(h)=-1$, then $\bar\gamma$ acts on $R_j$ by
$\exp(b\bar x_j)\mapsto\exp(a\bar x_j)\exp(-b\bar x_j)=\exp((a-b)\bar x_j)$,
and fixes $\exp(\frac a2\bar x_j)$, which contradicts (a).
Hence $\bar h=\id$, and the kernel of $\Gamma_j\to\Gamma_{j-1}$ consists of left translations by elements of $R_j$.
It is a discrete subgroup of $R_j\cong\R$, and it is nontrivial since it contains the image $\exp(D\bar x_j)\neq e$ of $\exp(Dx_j)\in L$.
Hence it is infinite cyclic, and (b) holds.

We now check that the $M_j$ satisfy conditions~I, II and~III (Definition~\ref{def:tower}).
Since $N_j$ is contractible and $\Gamma_j$ acts on it properly discontinuously and freely by (a),
$M_j$ is an infra-nilmanifold with universal covering $X_j=N_j$ and $\pi_1(M_j)=\Gamma_j$.
Since $q_j(\gamma x)=\bar\gamma\,q_j(x)$, the map $q_j$ induces a map $M_j\to M_{j-1}$.
The group $R_j$ acts on $N_j$ by left translations, making $q_j$ a principal $R_j$-bundle.
By (b), the kernel $Z_j$ of $\Gamma_j\to\Gamma_{j-1}$ is an infinite cyclic group consisting of left translations by elements of $R_j$.
Since $\Gamma_{j-1}$ acts freely on $N_{j-1}$,
an element of $\Gamma_j$ preserving a fibre $q_j^{-1}(y)$ lies in $Z_j$;
hence the fibre of $M_j\to M_{j-1}$ is $Z_j\backslash R_j\cong S^1$,
and local triviality follows from that of the principal $R_j$-bundle $q_j\colon N_j\to N_{j-1}$
over small open sets of $N_{j-1}$ which inject into $M_{j-1}$.
This gives condition~I, and the associated extension is $1\to Z_j\to\Gamma_j\to\Gamma_{j-1}\to1$.
For $\bar\gamma=(\bar g,\bar h)\in\Gamma_j$, $r\in R_j$ and $p\in N_j$,
\[
  \bar\gamma(r\,p)=\bar g\,\bar h(r)\,\bar h(p)=\bar h(r)\,\bar\gamma(p),
\]
since $\bar h(r)\in R_j$ is central.
Thus $\Gamma_j$ normalizes $R_j$, and $q_j$ is a $\Gamma_j$-equivariant principal $R_j$-bundle,
which gives conditions~II and~III.
Hence the manifolds $M_j$ form an $S^1$-fibred nilBott tower.

Finally, we show that the structure data of $M$ is $(c,\eps)$.
The structure data defined in \S\ref{sec:intro} refers to the almost-Bieberbach group $\rho(\pi)$ of \cite{Nak} recalled in \S\ref{subsec:tower},
whereas here $M$ is given as $\Gamma\backslash N$.
We may compute it from $\Gamma$, for the following reason.
In general, let $N=N_n\to\cdots\to N_1=\R$ be simply connected nilpotent Lie groups,
each $q_j\colon N_j\to N_{j-1}$ being the quotient by a one-dimensional central subgroup $R_j$,
and let $\Gamma\subset N\rtimes K$, with $K$ a maximal compact subgroup of $\Aut(N)$,
be such that $\Gamma$ descends to groups $\Gamma_j$ acting on $N_j$ as above and conditions (a) and (b) above hold.
Then the structure data of $M=\Gamma\backslash N$ may be computed from $\Gamma$, with the flag $\n_k=\Lie\ker(N\to N_{k-1})$.
Indeed, by the rigidity recalled in \S\ref{subsec:infranil}, $\Gamma$ is conjugate to the almost-Bieberbach group
$\rho(\pi)\subset N'\rtimes K'$ attached to the tower $M_n\to\cdots\to M_1$ in \S\ref{subsec:tower}
by an affine diffeomorphism $N\to N'$, $p\mapsto y\,B(p)$, for some $y\in N'$ and an isomorphism $B\colon N\to N'$.
Put $\Delta=\Gamma\cap N$ and $N_{(j)}=\ker(N\to N_{j-1})$.
The conjugation is compatible with the projections $\Gamma\to\Gamma_{j-1}$ and maps translations to translations,
so it maps $\Delta\cap N_{(j)}$, the group of translations in $\ker(\Gamma\to\Gamma_{j-1})$, onto the corresponding group for $\rho(\pi)$.
The image of $\Delta$ in $N_{j-1}$ lies in the discrete group $\Gamma_{j-1}$, so $\Delta N_{(j)}$ is closed in $N$,
and $(\Delta\cap N_{(j)})\backslash N_{(j)}$ is homeomorphic to a closed subset of the compact space $\Delta\backslash N$.
Hence $\Delta\cap N_{(j)}$ is a uniform lattice in $N_{(j)}$, and similarly for $\rho(\pi)$ and the corresponding kernel $N'_{(j)}$.
Therefore $dB$ maps the flag of $\Gamma$ onto that of $\rho(\pi)$, and a diagonal adapted basis for $\Gamma$
to one for $\rho(\pi)$ with the same structure constants and signs.

Since $H$ is finite, $\Gamma\subset N\rtimes K$ for some maximal compact subgroup $K$ of $\Aut(N)$,
so, as we have just seen, the structure data of $M$ may be computed from $\Gamma$.
Its holonomy group is $H$, acting on $\n$ diagonally in the adapted basis $x_1,\dots,x_n$ with signs $\eps$.
So $M$ has structure data $(c,\eps)$.
This completes the proof of Theorem~\ref{thm:B}.
\end{proof}

The construction generalizes that of real Bott manifolds.
Using a basis of $H\cong(\Z/2)^s$ obtained by Gaussian elimination, we attach to each basis element
a half translation in the direction just below its pivot.
The rationality of $c$ is used to find a pair of $H$-invariant lattices $L\subset L_{1/2}$ in $N$,
adapted to the basis, with $L_{1/2}/L$ elementary abelian.
This pair controls the translation parts of all elements of $\Gamma$ at once.
More generally, Theorem~\ref{thm:B} applies whenever $c$ becomes rational
after a change of basis that preserves the flag and the signs.
The converse also holds.

\subsection{Rationality of structure data}\label{subsec:converse}

In this subsection we prove the following converse of Theorem~\ref{thm:B} and deduce Corollary~\ref{cor:C} from it.

\begin{proposition}\label{prop:converse}
Let $M$ be an $S^1$-fibred nilBott manifold diffeomorphic to an infra-nilmanifold $\Gamma\backslash N$.
Then $M$ has a diagonal adapted basis whose structure constants are all rational.
\end{proposition}

By Theorem~\ref{thm:A}, $M$ has a diagonal adapted basis.
In what follows we fix such a basis $x_1,\dots,x_n$.

Call a change of basis
\begin{equation}\label{eq:admissible-change}
  x_k'=\sum_{j\ge k}a_{kj}\,x_j\qquad(a_{kk}\neq0,\ \text{and }a_{kj}=0\text{ whenever }\eps_j\neq\eps_k)
\end{equation}
\emph{flag- and sign-preserving}.
Since $a_{kj}\neq0$ implies $j\ge k$ and $\eps_j=\eps_k$, such a change preserves the flag $\{\n_k\}$, and $H$ acts on the new basis diagonally with the same signs $\eps$.
Conversely, every basis with properties (1) and (2) is obtained from $x_1,\dots,x_n$ in this way.
Indeed, $\eps_k(h)$ does not depend on the choice of basis, since it is the sign by which $h$ acts on the one-dimensional quotient $\n_k/\n_{k+1}$.

In the proof of Proposition~\ref{prop:converse} we use the following lemma.
\begin{lemma}\label{lem:split}
\begin{enumerate}[label=\textup{(\arabic*)}]
\item Let $E$ be a group, and let $C\subset E$ be a normal subgroup of finite index.
  Assume that $C$ is nilpotent and uniquely divisible.
  Then $E$ contains a finite subgroup which maps isomorphically onto $E/C$.
\item Let $N$ be a connected and simply connected nilpotent Lie group.
  Then every finite subgroup of $N\rtimes\Aut(N)$ has a fixed point in $N$.
\end{enumerate}
\end{lemma}

\begin{proof}
(1) We argue by induction on the nilpotency class of $C$.
The centre $Z(C)$ of $C$ is normal in $E$ and uniquely divisible, hence a $\Q$-vector space.
The quotient $C/Z(C)$ is again nilpotent and uniquely divisible:
divisibility passes to quotients, and $C/Z(C)$ is torsion-free since $C$ is torsion-free nilpotent.
By induction, $E/Z(C)$ contains a finite subgroup $\bar F$ mapping isomorphically onto $E/C$.
Let $E'$ be its preimage in $E$.
The extension $1\to Z(C)\to E'\to\bar F\to1$ splits, since $H^2(\bar F;Z(C))=0$ for a finite group $\bar F$ and a $\Q$-vector space $Z(C)$.
A splitting gives the required finite subgroup.

(2) Let $G\subset N\rtimes\Aut(N)$ be finite. We argue by induction on $\dim N$; the case $\dim N=0$ is trivial.
The centre $Z(N)\neq\{e\}$ of $N$ is a vector group preserved by every automorphism of $N$,
so $G$ acts on $N/Z(N)$ by affine transformations and, by induction, fixes a point $p\,Z(N)$.
Thus $G$ preserves the coset $p\,Z(N)$.
For $(t,B)\in G$ we have $(t,B)(p)=p\,y_0$ with $y_0\in Z(N)$, and hence $(t,B)(p\,y)=t\,B(p)\,B(y)=p\,y_0\,B(y)$ for $y\in Z(N)$.
So $G$ acts on the vector space $Z(N)$ by the affine maps $y\mapsto y_0+B(y)$ (written additively),
and the barycentre of a $G$-orbit in $Z(N)$ is a fixed point $y_1$. Then $p\,y_1$ is fixed by $G$.
\end{proof}

\begin{proof}[Proof of Proposition~\ref{prop:converse}]
Let $M$ be an $S^1$-fibred nilBott manifold diffeomorphic to an infra-nilmanifold $\Gamma\backslash N$.
Let $\{\n_k\}$ be the flag of the tower, and let $N_j$ be as in \eqref{eq:groups}. Putting $N_{(k)}=\exp\n_k$, we have $N/N_{(k)}\cong N_{k-1}$.
Let $\Delta=\Gamma\cap N$, and put
\[
  N_\Q=\{\,x\in N : x^k\in\Delta\ \text{for some }k\ge1\,\},\qquad \n_\Q=\log N_\Q .
\]
By Mal'cev's theory \cite{Mal, Rag}, $N_\Q$ is a subgroup of $N$, and $\n_\Q$ is a $\Q$-Lie subalgebra of $\n$ with $\n=\n_\Q\otimes_\Q\R$.

We first show that $\n_k\cap\n_\Q$ is a $\Q$-form of $\n_k$ for each $k$.
For a general infra-nilmanifold, a subalgebra of $\n$ need not have this property, but for an $S^1$-fibred nilBott manifold we have the following.
For each $k$, the image of $\Delta$ in $N_{k-1}=N/N_{(k)}$ lies in the discrete group $\Gamma_{k-1}$.
Hence, as in the last part of the proof of Theorem~\ref{thm:B}, $\Delta\cap N_{(k)}$ is a uniform lattice in $N_{(k)}$.
Therefore $\n_k\cap\n_\Q$ is a $\Q$-form of $\n_k$ \cite[\S5.1]{CG}.

Next we show that, after replacing $\n_\Q$ by a suitable conjugate, the holonomy $H$ preserves it.
Conjugation by each element of $\Gamma$ preserves $\Delta$, hence also $N_\Q$.
So $E:=N_\Q\cdot\Gamma$ is a subgroup of $N\rtimes\Aut(N)$.
We obtain an extension
\[
  1\longrightarrow N_\Q\longrightarrow E\longrightarrow H\longrightarrow1.
\]
Since $N_\Q$ is nilpotent and uniquely divisible, Lemma~\ref{lem:split}\,(1) gives a finite subgroup $\bar F\subset E$
mapping isomorphically onto $H$. Let $(t_h,h)\in\bar F$ \textup($t_h\in N$, $h\in H$\textup).
The translation part $t_h$ need not lie in $N_\Q$.
By Lemma~\ref{lem:split}\,(2), $\bar F$ fixes a point $p\in N$, that is, $t_h\,h(p)=p$ for all $h\in H$.
For $x\in N_\Q$, using $t_h\,h(p)=p$ we obtain
\[
  (t_h,h)\,x\,(t_h,h)^{-1}=t_h\,h(x)\,t_h^{-1}=p\,h\bigl(p^{-1}x\,p\bigr)\,p^{-1}.
\]
Since conjugation by $(t_h,h)\in E$ preserves the normal subgroup $N_\Q$ of $E$, the left-hand side lies in $N_\Q$.
Hence each $h\in H$ preserves $N_\Q':=p^{-1}N_\Q\,p$, and therefore also $\n_\Q':=\log N_\Q'=\Ad(p^{-1})\,\n_\Q$.
Since $\Ad(p^{-1})$ is a Lie algebra automorphism of $\n$ preserving each ideal $\n_k$,
$\n_\Q'$ is again a $\Q$-Lie subalgebra with $\n=\n_\Q'\otimes_\Q\R$,
and $\n_k\cap\n_\Q'=\Ad(p^{-1})(\n_k\cap\n_\Q)$ is a $\Q$-form of $\n_k$ by what we have shown above.

Finally, we construct a diagonal adapted basis with rational structure constants.
Since $H$ preserves $\n_k$ and $\n_\Q'$, each $V_k:=\n_k\cap\n_\Q'$ is a $\Q[H]$-submodule of $\n_\Q'$ and a $\Q$-form of $\n_k$.
By Maschke's theorem \cite{CR}, $V_{k+1}$ has an $H$-invariant complement in $V_k$.
This complement is one-dimensional over $\Q$.
Since $H$ acts on $\n_k/\n_{k+1}$ by $\eps_k$, it acts on the complement by $\eps_k$.
Choose a nonzero vector $x_k'$ in it.
Then $x_1',\dots,x_n'$ is a $\Q$-basis of $\n_\Q'$ with $\langle x_k',\dots,x_n'\rangle=\n_k$ and $h\,x_k'=\eps_k(h)x_k'$.
Since $\n_\Q'$ is closed under the bracket, the structure constants with respect to $x'$ are rational.
Hence the basis $x_1',\dots,x_n'$ of $\n_\Q'$ above is a diagonal adapted basis of $\n$, and its structure constants are rational.
\end{proof}

Proposition~\ref{prop:converse} yields the following Corollary~\ref{cor:C}.

\begin{restatement}{Corollary~\ref{cor:C}}
Let $H\subset\{1\}\times\{\pm1\}^{n-1}$ be a subgroup, and let $(c,\eps)$ be an admissible pair for $H$.
Then the following are equivalent.
\begin{enumerate}[label=\textup{(\roman*)}]
\item $(c,\eps)$ is the structure data of some $S^1$-fibred nilBott manifold
  with respect to a diagonal adapted basis.
\item The Lie algebra $\n$ defined by $c$ (with basis $x_1,\dots,x_n$) has a basis $x'$ of the form $x_k'=\sum_{j\ge k}a_{kj}x_j$,
  with $a_{kk}\neq0$ and $a_{kj}=0$ whenever $\eps_j\neq\eps_k$,
  with respect to which all structure constants of $\n$ are rational.
\end{enumerate}
\end{restatement}

\begin{proof}
By Proposition~\ref{prop:converse} and the remark after \eqref{eq:admissible-change}, (i) clearly implies (ii).

Conversely, we show that (ii) implies (i). Suppose that a flag- and sign-preserving change of basis transforms $c$ into rational constants $c'$.
Then $(c',\eps)$ is again an admissible pair for $H$.
By Theorem~\ref{thm:B}, there is an $S^1$-fibred nilBott manifold $M$ with structure data $(c',\eps)$
with respect to a basis $x'$.
In its construction, $\langle x_k',\dots,x_n'\rangle$ is the flag $\{\n_k\}$ of the tower,
and, as shown in the proof of Theorem~\ref{thm:B} (\S\ref{subsec:proofB}), we may compute the structure data in this model.
Apply the inverse change of basis to $x'$.
It is again flag- and sign-preserving, so it gives a diagonal adapted basis of $M$.
With respect to this basis, the structure constants are $c$.
\end{proof}

\begin{remark}
The change from $x$ to the basis in Proposition~\ref{prop:converse} may involve the triangular terms $a_{kj}$ with $j>k$ and $\eps_j=\eps_k$.
A rescaling of the $x_k$ alone does not always suffice.
For example, let $n=5$ and $H=1$, and let the nonzero brackets be
\[
  [x_1,x_3]=[x_1,x_4]=[x_2,x_3]=x_5,\qquad [x_2,x_4]=\sqrt2\,x_5 .
\]
The quantity $c_{13}^5c_{24}^5/(c_{14}^5c_{23}^5)=\sqrt2$ is invariant under rescaling,
so no rescaling makes all structure constants rational.
On the other hand, for $x_1'=\frac{\sqrt2}{1-\sqrt2}(x_1-x_2)$, $x_4'=\frac1{\sqrt2}x_4$ and $x_k'=x_k$ $(k=2,3,5)$,
the nonzero brackets are $[x_1',x_4']=[x_2',x_3']=[x_2',x_4']=x_5'$.

Moreover, if $\n$ admits no rational form at all, then $N$ has no lattice \cite{Mal, Rag},
and, for any $H$, no admissible pair for $H$ defining $\n$ is the structure data of an $S^1$-fibred nilBott manifold.
\end{remark}

\section{Real cohomology and examples}\label{sec:cohomology}

In this section we prove Corollary~\ref{cor:D}, record some consequences, and give examples.
In \S\ref{subsec:classical} we recall a general formula for the real cohomology of infra-nilmanifolds, Proposition~\ref{prop:cohomology}.
In \S\ref{subsec:proofD} we prove Corollary~\ref{cor:D} and deduce Corollary~\ref{cor:consequences}.
In \S\ref{subsec:hand} we compute by hand the Betti numbers for all admissible pairs when $n=2,3$ and for one example when $n=4$,
and we construct some of them explicitly.
One of them is non-orientable and is not homotopy equivalent to any $S^1$-fibred nilBott manifold of finite type.

\subsection{A classical formula}\label{subsec:classical}

We first recall a general formula for infra-nilmanifolds,
which uses nothing specific to $S^1$-fibred nilBott towers.
Let $N$ be a connected and simply connected nilpotent Lie group,
$\Gamma\subset N\rtimes K$ an almost-Bieberbach group,
$\Delta=\Gamma\cap N$, $F=\Gamma/\Delta$, and $H\cong F$ the holonomy group (\S\ref{subsec:holflag}).

Let $(\Lambda\n^*,d)$ be the Chevalley--Eilenberg complex of $\n$, that is,
the complex of left-invariant differential forms on $N$, with
$d\theta(X,Y)=-\theta([X,Y])$ for $\theta\in\n^*$ and $X,Y\in\n$.
The group $H\subset\Aut(\n)$ acts on $\Lambda\n^*$ by $h\cdot\omega:=\omega\circ(h^{-1}\times\cdots\times h^{-1})$;
since each $h$ is a Lie algebra automorphism, this action commutes with $d$.

\begin{theorem}[Nomizu \cite{Nom}]\label{thm:nomizu}
Let $\Delta$ be a uniform lattice in $N$.
Left-invariant forms on $N$ descend to the nilmanifold $\Delta\backslash N$,
and the resulting inclusion $\Lambda\n^*\hookrightarrow\Omega^*(\Delta\backslash N)$
induces an isomorphism $H^*(\Lambda\n^*,d)\cong H^*(\Delta\backslash N;\R)$.
\end{theorem}

\begin{proposition}\label{prop:cohomology}
There is an isomorphism
\[
  H^*(\Gamma\backslash N;\R)\cong H^*\bigl((\Lambda\n^*)^H,d\bigr).
\]
\end{proposition}

This is well known (see, e.g., \cite{Dek}), but we recall the proof for the reader's convenience.

\begin{proof}
Put $M'=\Delta\backslash N$ and $M=\Gamma\backslash N$.
Since $\Delta$ is normal in $\Gamma$, the action of $\Gamma$ on $N$ induces an action of $F=\Gamma/\Delta$ on $M'$,
and this action is free because $\Gamma$ acts freely on $N$:
if $\gamma(\Delta p)=\Delta p$, then $\delta^{-1}\gamma$ fixes $p$ for some $\delta\in\Delta$,
so $\gamma=\delta\in\Delta$.
Thus $M'\to M=M'/F$ is a regular covering with deck group $F$, and the transfer gives
$H^*(M;\R)\cong H^*(M';\R)^F$ (see, e.g., \cite[Chapter~III, Theorem~2.4]{Bre}).

Let $\gamma=(m,\alpha)\in\Gamma$, put $t=m\,\chi(\alpha)$, and let $\theta$ be a left-invariant form.
By \eqref{eq:seifert}, $\gamma^*\theta=(L_t\circ A_\alpha)^*\theta=A_\alpha^*(L_t^*\theta)=A_\alpha^*\theta$,
which is again left-invariant and is given at $e$ by $\theta\circ d\alpha=(d\alpha)^{-1}\cdot\theta$.
Hence the isomorphism of Theorem~\ref{thm:nomizu} is $F$-equivariant,
where $\alpha\in F$ acts on $\Lambda\n^*$ by $(d\alpha)^{-1}$.
Since $\alpha\mapsto d\alpha$ is an isomorphism $F\cong H$ (Lemma~\ref{lem:FH}), the $F$-invariants are the $H$-invariants.
Consequently $H^*(M';\R)^F\cong H^*(\Lambda\n^*,d)^H$.
Finally, since $H$ is finite and the coefficients have characteristic zero,
the averaging operator $\frac1{|H|}\sum_{h\in H}h$ is a projection onto $(\Lambda\n^*)^H$ commuting with $d$,
so that $H^*(\Lambda\n^*,d)^H\cong H^*\bigl((\Lambda\n^*)^H,d\bigr)$.
\end{proof}

\subsection{Proof of Corollary~\ref{cor:D} and consequences}\label{subsec:proofD}

\begin{restatement}{Corollary~\ref{cor:D}}
Let $M$ be an $S^1$-fibred nilBott manifold, let $x_1,\dots,x_n$ be a diagonal adapted basis,
and let $\theta^1,\dots,\theta^n$ be its dual basis.
Let $\eps_k$ and $c_{ij}^k$ be defined by $h\,x_k=\eps_k(h)\,x_k$ and $[x_i,x_j]=\sum_kc_{ij}^k\,x_k$, as in Theorem~\ref{thm:A}.
Then
\[
  H^*(M;\R)\cong H^*\bigl((\Lambda\n^*)^H,\,d\bigr),
\]
where $(\Lambda\n^*)^H$ is spanned by the monomials $\theta^{i_1}\wedge\cdots\wedge\theta^{i_p}$
with $\eps_{i_1}\cdots\eps_{i_p}\equiv1$,
and $d\theta^k=-\sum_{i<j}c_{ij}^k\,\theta^i\wedge\theta^j$.
\end{restatement}

\begin{proof}
Since $M$ is an infra-nilmanifold, Proposition~\ref{prop:cohomology} gives $H^*(M;\R)\cong H^*\bigl((\Lambda\n^*)^H,d\bigr)$.
It therefore suffices to check that $(\Lambda\n^*)^H$ and $d$ are as described in the statement.

First we determine $(\Lambda\n^*)^H$.
Since $h\,x_k=\eps_k(h)\,x_k$ and $\eps_k(h)^2=1$, the dual basis satisfies $h\cdot\theta^k=\theta^k\circ h^{-1}=\eps_k(h)\,\theta^k$.
Hence
\[
  h\cdot(\theta^{i_1}\wedge\cdots\wedge\theta^{i_p})
  =\eps_{i_1}(h)\cdots\eps_{i_p}(h)\;\theta^{i_1}\wedge\cdots\wedge\theta^{i_p},
\]
and the monomials $\theta^{i_1}\wedge\cdots\wedge\theta^{i_p}$ form a basis of $\Lambda\n^*$ consisting of simultaneous eigenvectors of $H$.
Therefore $(\Lambda\n^*)^H$ is spanned by those monomials with $\eps_{i_1}(h)\cdots\eps_{i_p}(h)=1$ for all $h\in H$.

Next we determine $d$.
Substituting $[x_i,x_j]=\sum_kc_{ij}^k\,x_k$ into $d\theta(X,Y)=-\theta([X,Y])$, we obtain $d\theta^k=-\sum_{i<j}c_{ij}^k\,\theta^i\wedge\theta^j$.
Moreover, by Theorem~\ref{thm:A}\,(3), the only terms $\theta^i\wedge\theta^j$ occurring in $d\theta^k$ are those with $i,j<k$ and $\eps_i\eps_j=\eps_k$.

Consequently, the complex $\bigl((\Lambda\n^*)^H,d\bigr)$, and hence the Betti numbers of $M$,
are determined by the structure constants $c=(c_{ij}^k)$ and the characters $\eps_2,\dots,\eps_n$ alone.
\end{proof}

We record two immediate consequences of Corollary~\ref{cor:D}.

\begin{corollary}\label{cor:consequences}
Let $b_j$ be the $j$-th Betti number of an $S^1$-fibred nilBott manifold $M$.
\begin{enumerate}[label=\textup{(\arabic*)}]
\item $b_1\ge1$.
\item $M$ is orientable if and only if $\eps_2\cdots\eps_n\equiv1$ on $H$.
  In that case $b_n=1$; otherwise $b_n=0$.
\end{enumerate}
\end{corollary}

\begin{proof}
(1) By Theorem~\ref{thm:A}\,(3), there is no $c_{ij}^1\neq0$, so $d\theta^1=0$;
and $\theta^1$ is $H$-invariant since $\eps_1\equiv1$.
As there are no nonzero exact $1$-forms, $\theta^1$ defines a nonzero class in $H^1(M;\R)$.

(2) The space $\Lambda^n\n^*$ is spanned by $\theta^1\wedge\cdots\wedge\theta^n$,
on which $h\in H$ acts by $\eps_1(h)\cdots\eps_n(h)=\eps_2(h)\cdots\eps_n(h)$.
Since $\n$ is nilpotent, $d\colon\Lambda^{n-1}\n^*\to\Lambda^n\n^*$ is zero.
Hence by Corollary~\ref{cor:D}, $b_n=1$ if $\eps_2\cdots\eps_n\equiv1$ and $b_n=0$ otherwise.
For a closed connected manifold, $b_n=1$ if and only if it is orientable.
\end{proof}

\begin{remark}
For finite type, $N=\R^n$ is abelian, so $d=0$ and $b_j$ is the number of
$H$-invariant monomials of degree $j$.
For real Bott manifolds this agrees with the description of
$H^*(M;\Q)$ as the invariant part of $H^*(T^n;\Q)$ given in the proof of \cite[Proposition~8.2]{CMO},
and the values of $b_j$ also agree with the counting formula of \cite[Lemma~2.1]{Ish}.
\end{remark}

\subsection{Betti numbers of $S^1$-fibred nilBott manifolds in dimensions $2$, $3$ and $4$}\label{subsec:hand}

For a closed $n$-dimensional manifold $M$, we write $b_k=\dim_\R H^k(M;\R)$ $(k=0,\dots,n)$ for the $k$-th Betti number of $M$,
and call $(b_0,\dots,b_n)$ the Betti sequence of $M$.
In this subsection we compute the Betti numbers of $S^1$-fibred nilBott manifolds
for all admissible pairs when $n=2,3$, and for one example when $n=4$.
More precisely, we proceed as follows.
We take a subgroup $H\subset\{1\}\times\{\pm1\}^{n-1}$ and an admissible pair $(c,\eps)$ for $H$ such that all $c_{ij}^k$ are rational,
and, using Corollary~\ref{cor:D}, we compute the dimensions $\dim H^k\bigl((\Lambda\n^*)^H,d\bigr)$ of the cohomology of the complex $\bigl((\Lambda\n^*)^H,d\bigr)$
obtained from the dual $\n^*$ of the nilpotent Lie algebra $\n$ associated with $(c,\eps)$ (see the proof of Theorem~\ref{thm:B}).
By Theorem~\ref{thm:B}, there always exists an $S^1$-fibred nilBott manifold $M$ corresponding to the given $H$ and $(c,\eps)$,
and by Corollary~\ref{cor:D}, its $k$-th Betti number is $b_k=\dim H^k\bigl((\Lambda\n^*)^H,d\bigr)$.
We also construct some of these manifolds explicitly.
In what follows, we write $H=\langle h_1,\dots,h_r\rangle$ for the subgroup generated by the sign vectors $h_1,\dots,h_r$.

\emph{The case $n=2$.}
Here $\n=\R^2$ and $c=0$.
For $H=1$ we obtain the torus $T^2$, with Betti numbers $(1,2,1)$,
and for $H=\langle(+,-)\rangle$ the Klein bottle, with Betti numbers $(1,1,0)$.

\emph{The case $n=3$.}
By condition~(ii) of Definition~\ref{def:admissible}, the only structure constant that can be nonzero is $c_{12}^3$.
Replacing $x_3$ by a nonzero multiple, which is a flag- and sign-preserving change of basis,
we may assume that either $c=0$ or $[x_1,x_2]=x_3$ (the Heisenberg Lie algebra).
If $c=0$, then the exterior derivative $d$ on $(\Lambda\n^*)^H$ vanishes, and the Betti numbers are the numbers of $H$-invariant monomials in each degree.
If $[x_1,x_2]=x_3$, then $d\theta^3=-\theta^1\wedge\theta^2$,
and condition~(iii) and $\eps_1\equiv1$ give $\eps_3=\eps_1\eps_2=\eps_2$, so that $H=1$ or $H=\langle(+,-,-)\rangle$.
For $H=\langle(+,-,-)\rangle$, the invariant monomials are $1$, $\theta^1$, $\theta^2\wedge\theta^3$ and $\theta^1\wedge\theta^2\wedge\theta^3$,
and $d$ vanishes on them since $d(\theta^2\wedge\theta^3)=-\theta^2\wedge d\theta^3=0$.
Table~\ref{tab:n3} lists the resulting Betti numbers for all admissible pairs with $n=3$.

\begin{table}[ht]
\centering
\small
\begin{tabular}{@{}lllll@{}}
\toprule
$H$ & $c$ & $(b_0,\dots,b_3)$ & orientable & example \\
\midrule
$1$ & $0$ & $(1,3,3,1)$ & yes & $T^3=G_1$ \\
$\langle(+,-,+)\rangle$ & $0$ & $(1,2,1,0)$ & no & $\mathcal{K}\times S^1=B_1$ \\
$\langle(+,+,-)\rangle$ & $0$ & $(1,2,1,0)$ & no & $S^1\times \mathcal{K}\cong B_1$ \\
$\langle(+,-,-)\rangle$ & $0$ & $(1,1,1,1)$ & yes & $G_2$ \\
$\langle(+,-,+),(+,+,-)\rangle$ & $0$ & $(1,1,0,0)$ & no & $B_3$ \\
$1$ & Heis & $(1,2,2,1)$ & yes & Heisenberg nilmanifold \\
$\langle(+,-,-)\rangle$ & Heis & $(1,1,1,1)$ & yes & Heisenberg infra-nilmanifold \\
\bottomrule
\end{tabular}
\caption{Admissible pairs for $n=3$, up to rescaling of $x_3$.
In the column $c$, ``Heis'' means $[x_1,x_2]=x_3$.
For $c=0$, the examples are the flat manifolds constructed in the proof of Theorem~\ref{thm:B},
and $\mathcal{K}$ denotes the Klein bottle; $G_1,G_2,B_1,B_3$ are in the notation of \cite{Wol}.
The manifolds $\mathcal{K}\times S^1$ and $S^1\times \mathcal{K}$ are diffeomorphic, but their towers differ: $M_2$ is $\mathcal{K}$ and $T^2$, respectively.}
\label{tab:n3}
\end{table}

There are five Betti sequences for $n=3$, and $(1,2,2,1)$ occurs only for $c\neq0$.
By \cite[Propositions~1.3 and~1.4]{Nak} (see also \cite{LM}),
the $3$-dimensional $S^1$-fibred nilBott manifolds are the flat manifolds $G_1,G_2,B_1,\dots,B_4$ (notation of \cite{Wol})
and the Heisenberg nil- and infra-nilmanifolds.
Betti numbers do not distinguish $B_1$ from $B_2$, nor $B_3$ from $B_4$.
The Hantzsche--Wendt manifold $G_6$ has $b_1=0$, so it is not an $S^1$-fibred nilBott manifold.

The Heisenberg infra-nilmanifold in Table~\ref{tab:n3} has the same Betti numbers as the flat manifold $G_2$,
but it is not homotopy equivalent to $G_2$, since its fundamental group is not virtually abelian.

\emph{The case $n=4$.}
In dimension $4$ there are $S^1$-fibred nilBott manifolds with nontrivial holonomy
and with Betti numbers that do not occur for finite type.
We construct one of them explicitly.
Let $\n$ have the single nontrivial bracket $[x_1,x_3]=x_4$,
so that $\n=\mathfrak{h}_3\oplus\R x_2$ with $\mathfrak{h}_3=\langle x_1,x_3,x_4\rangle$, and $d\theta^4=-\theta^1\wedge\theta^3$.
Let $H=\langle(+,-,+,+)\rangle$; condition~(iii), which requires $\eps_4=\eps_3$, holds.
We realize $N=\mathrm{Heis}\times\R$ as $\R^4$ with coordinates $(a,u,b,z)$
corresponding to $x_1,x_2,x_3,x_4$, and product
\[
  (a,u,b,z)\cdot(a',u',b',z')=(a+a',\,u+u',\,b+b',\,z+z'+ab').
\]
The tower of \S\ref{subsec:tower} is given by
$R_4=\{(0,0,0,z)\}$, then the $b$-direction, then the $u$-direction, with base coordinate $a$;
the quotients are $N_3=\R^3$ with coordinates $(a,u,b)$, $N_2=\R^2$ with coordinates $(a,u)$, and $N_1=\R$.

Let
\[
  \Delta=\{(a,u,b,z) : a,u,b\in\Z,\ z\in\tfrac12\Z\},
\]
which is a lattice of $N$, and let $A\in\Aut(N)$ be $A(a,u,b,z)=(a,-u,b,z)$.
Put $\tau=(\tfrac12,0,0,0)$ and $\gamma=(\tau,A)$, so that
\[
  \gamma\cdot(a,u,b,z)=\bigl(a+\tfrac12,\ -u,\ b,\ z+\tfrac b2\bigr).
\]
A direct computation gives $\tau(a,u,b,z)\tau^{-1}=(a,u,b,z+\tfrac b2)$,
so conjugation by $\gamma$ preserves $\Delta$,
and $\gamma^2=(\tau A(\tau),\id)=((1,0,0,0),\id)\in\Delta$.
Let $\Gamma$ be the group generated by $\Delta$ and $\gamma$.
Then $\Gamma=\Delta\sqcup\Delta\gamma$, $\Gamma\cap N=\Delta$ and $H=\{1,\mathrm{diag}(1,-1,1,1)\}$
in the basis $(x_1,x_2,x_3,x_4)$, that is, $\eps=(+,-,+,+)$;
as in the proof of Theorem~\ref{thm:B}, once $M=\Gamma\backslash N$ is shown to be an $S^1$-fibred nilBott manifold below,
these are its holonomy group and signs.

We check conditions (a) and (b) in \S\ref{subsec:proofB}.
Every element of $\Gamma\setminus\Delta$ shifts the coordinate $a$ by an element of $\Z+\frac12$,
and the same holds for its images in $N_3$, $N_2$ and $N_1$;
hence all $\Gamma_j$ act freely, and they act properly discontinuously with compact quotient
since they contain the lattices induced by $\Delta$ with index~$2$.
The kernels of $\Gamma_j\to\Gamma_{j-1}$ are the translations by
$\{(0,0,0,z):z\in\frac12\Z\}$, $\{(0,0,b):b\in\Z\}$ and $\{(0,u):u\in\Z\}$ for $j=4,3,2$, respectively,
since no element of $\Gamma\setminus\Delta$ acts trivially on $N_1$.
Thus the argument of \S\ref{subsec:proofB} shows that $M=\Gamma\backslash N$ is an $S^1$-fibred nilBott manifold,
of infinite type since $N$ is not abelian.
Its tower is
\[
  M\longrightarrow M_3\longrightarrow \mathcal{K}\longrightarrow S^1,
\]
where $\mathcal{K}=\Gamma_2\backslash\R^2$ is the Klein bottle and $M_3=\Gamma_3\backslash\R^3\cong \mathcal{K}\times S^1$.

By Corollary~\ref{cor:D}, $(\Lambda\n^*)^H$ is spanned by the monomials not containing $\theta^2$,
and $d\theta^4=-\theta^1\wedge\theta^3$, $d\theta^1=d\theta^3=0$.
In degrees $0,\dots,4$ the invariant complex has dimensions $1,3,3,1,0$,
and the only nonzero differential is $d\colon\langle\theta^4\rangle\to\langle\theta^1\wedge\theta^3\rangle$.
Hence
\[
  (b_0,\dots,b_4)=(1,\ 3-1,\ 3-1,\ 1,\ 0)=(1,2,2,1,0).
\]
In particular $M$ is non-orientable.
Moreover, $M$ is not homotopy equivalent to any $S^1$-fibred nilBott manifold $M'$ of finite type.
Indeed, such $M'$ has $N=\R^4$ (see the proof of \cite[Theorem~1.2, Case~I]{Nak}),
so its structure data has $c=0$, and its Betti numbers are the numbers of $H'$-invariant monomials,
where $H'$ and $\eps'$ denote the holonomy group and the signs of $M'$.
Suppose that they are $(1,2,2,1,0)$.
Since $\eps'_1\equiv1$ and $b_1=2$, exactly one of $\eps'_2,\eps'_3,\eps'_4$ is trivial; let $\eps'_a,\eps'_b$ be the other two.
The invariant monomials of degree~$2$ are $\theta^1\wedge\theta^k$ for the trivial $\eps'_k$, and $\theta^a\wedge\theta^b$ if $\eps'_a=\eps'_b$.
Hence $b_2=2$ forces $\eps'_a=\eps'_b$, so $\eps'_1\cdots\eps'_4\equiv1$,
and $M'$ is orientable, which contradicts $b_4=0$.

\begin{remark}
The pair $(c,\eps)$ determines the real cohomology, but not the diffeomorphism type.
For example, for $k\ge1$ let $[x_1,x_2]=k\,x_3$, and let $M$ be the Heisenberg nilmanifold
given by the lattice generated by $\exp x_1,\exp x_2,\exp x_3$.
With respect to the basis $x_1,x_2,kx_3$, the structure data of $M$ is the same for all $k$,
but $H_1(M;\Z)\cong\Z^2\oplus\Z/k$ depends on $k$.
\end{remark}

\subsection*{Acknowledgements}
The author would like to thank Mikiya Masuda, Hisashi Kasuya and Yoshikazu Ohata
for their helpful comments and advice.
The author used Claude (Anthropic) for help with the English text and for checking computations,
and takes full responsibility for the content.

\end{document}